\documentclass[11pt,a4paper]{amsart}
\usepackage[T1]{fontenc}
\usepackage{lmodern,amssymb,microtype}
\usepackage[margin=2.55cm]{geometry}

\usepackage{tikz}
\usepackage[hidelinks,hypertexnames=false]{hyperref}
\hypersetup{pdftitle={The exponential connection and Schanuel's conjecture for power series},pdfauthor={Piotr Kowalski},pdfkeywords={Ax--Schanuel theorems, Schanuel's conjecture for power series, principal connections, horizontal leaves, differential Galois groups, functional transcendence}}
\newtheorem{theorem}{Theorem}[section]
\newtheorem{proposition}[theorem]{Proposition}
\newtheorem{corollary}[theorem]{Corollary}
\newtheorem{lemma}[theorem]{Lemma}
\theoremstyle{definition}
\newtheorem{example}[theorem]{Example}
\newtheorem{definition}[theorem]{Definition}
\theoremstyle{remark}
\newtheorem{remark}[theorem]{Remark}
\newtheorem*{unnumremark}{Remark}
\numberwithin{equation}{section}

\newcommand{\C}{\mathbb C}
\newcommand{\Q}{\mathbb Q}
\newcommand{\Z}{\mathbb Z}
\newcommand{\Ga}{\mathbb G_a}
\newcommand{\Gm}{\mathbb G_m}
\newcommand{\dd}{\mathrm d}
\newcommand{\zar}{\mathrm{Zar}}
\newcommand{\an}{\mathrm{an}}
\newcommand{\sm}{\mathrm{sm}}
\DeclareMathOperator{\Ad}{Ad}
\DeclareMathOperator{\Lie}{Lie}
\DeclareMathOperator{\Gal}{Gal}
\DeclareMathOperator{\rk}{rank}
\DeclareMathOperator{\trdeg}{trdeg}
\newcommand{\secref}[1]{\S\ref{part:#1}}
\definecolor{sea}{gray}{0.03}
\definecolor{ink}{gray}{0.27}
\definecolor{muted}{gray}{0.38}
\title[The exponential connection and Schanuel's conjecture]{The exponential connection\\and Schanuel's conjecture for power series}
\author[P. KOWALSKI]{Piotr Kowalski$^{\diamondsuit}$}
\thanks{$^{\diamondsuit}$
 Supported by the Narodowe Centrum Nauki grant no. 2021/43/B/ST1/00405 and by the T\"{u}bitak grant no. 1001-124F359.}
\address{$^{\diamondsuit}$Instytut Matematyczny\\
Uniwersytet Wroc{\l}awski\\
Wroc{\l}aw\\
Poland}
\email{\href{mailto:pkowa@math.uni.wroc.pl}{pkowa@math.uni.wroc.pl}}
\urladdr{\url{http://www.math.uni.wroc.pl/~pkowa/}}
\date{}

\begin{document}
\begin{abstract}
In this expository paper, we give two proofs of Schanuel's conjecture for power series, first proved by Ax in 1971. Our starting point is the observation that the graph of the exponential function is a horizontal leaf for two different principal connections on \(\mathbb A^1\times\Gm\). Interchanging the projections changes the structure group from \(\Gm\) to \(\Ga\) while preserving the horizontal leaves. We show that the Ax--Schanuel theorem of Bl\'azquez-Sanz, Casale, Freitag and Nagloo, even when restricted to trivial principal bundles with vector structure groups, yields both a proof of Schanuel's conjecture for power series and a proof of Ax's analytic intersection theorem. We also announce the two main results of a forthcoming joint paper with Jakub Gogolok, the Displacement Theorem and the Formal Orbit Theorem. Both hold in arbitrary characteristic. A consequence of the latter describes the local image of an algebraic variety in horizontal coordinates and yields our first proof of Ax's theorem for power series.
\end{abstract}
\maketitle
\vspace{-1.8\baselineskip}

\setcounter{tocdepth}{3}
\makeatletter
\begingroup
\def\l@section{\@tocline{1}{.2\baselineskip}{0pt}{}{\bfseries}}
\def\l@subsection{\@tocline{2}{0pt}{1.8em}{5pc}{}}
\def\l@subsubsection{\@tocline{3}{0pt}{4.3em}{7pc}{}}
\tableofcontents\removelastskip
\endgroup
\makeatother
\newpage

\addtolength{\abovedisplayskip}{-3pt}
\addtolength{\belowdisplayskip}{-3pt}

\section*{Introduction}
The two equations
\[
              \frac{\dd u}{u}=\dd x
           \qquad\text{and}\qquad
              \dd x=\frac{\dd u}{u}
\]
say exactly the same thing. Why should we write them both down? In the first we think of \(u\) as a function of \(x\), and in the second we think of \(x\) as a function of \(u\). Through the point \((0,1)\) the first equation gives the exponential function. The second gives a local branch of the logarithm. We are looking at the same curve near \((0,1)\) with a different choice of projection.

This elementary observation has a useful consequence for a problem in transcendence theory. Let \(x_1,\ldots,x_n\) be formal power series in \(t\) with complex coefficients and zero constant terms. Schanuel conjectured that if these series are linearly independent over \(\Q\), then
\[
   \trdeg_{\C(t)}\C(t)(x_1,\ldots,x_n,e^{x_1},\ldots,e^{x_n})
   \geqslant n .
\]
Ax proved this conjecture in~\cite{Ax71}. We shall give two proofs of his more general theorem for formal power series in several variables.

In a recent paper~\cite{Pil}, Anand Pillay expresses the hope that his exposition of Ax's theorem may serve as an entry point to the subject for students. We hope that the present paper may serve a similar purpose for the Ax--Schanuel theorems for principal connections.

With this aim in mind, we have organized the paper around a single example, namely the exponential map
\[
             \exp\colon\Ga^{\an}\longrightarrow\Gm^{\an}.
\]
We introduce the general notions of principal bundles, principal connections, connection forms, horizontal leaves and horizontal trivializations, illustrating each of them by means of this example. In particular, we do not assume any prior familiarity with the theory of principal connections.

Having introduced these notions, we state two general Ax--Schanuel theorems for principal connections. We then return to our example and show how each of these theorems yields a proof of Ax's theorem for formal power series. For this purpose, we pass from the exponential map to its \(n\)-fold product.

Both proofs use the same horizontal leaf in \(\mathbb A^n\times\Gm^n\), but correspond to the two different projections of this product.

For the first projection the structure group is a torus, and for the second it is a vector group. This matters because the Ax--Schanuel theorem of Bl\'azquez-Sanz, Casale, Freitag and Nagloo~\cite{BCFN} requires a property of the group called \emph{sparsity}. When \(n\geqslant2\), the torus fails this condition. The vector group satisfies it for every \(n\).

In a forthcoming joint paper with Jakub Gogolok~\cite{Conn}, we prove two Ax--Schanuel theorems in arbitrary characteristic. In \secref{B.2} we announce the two main results of that paper, the Displacement Theorem (Theorem~\ref{thm:displacement}) and the Formal Orbit Theorem (Theorem~\ref{thm:formal-orbit}), under simplifying assumptions. The latter, in its full form, simultaneously generalizes Ax's formal intersection theorem and the Ax--Schanuel theorem for principal connections of Bl\'azquez-Sanz, Casale, Freitag and Nagloo.

A version of Ax's formal intersection theorem in arbitrary characteristic was announced in~\cite[Theorem~6.1]{Green}. Here we announce another consequence of the Formal Orbit Theorem. Theorem~\ref{thm:horizontal} describes the local image of an algebraic variety in horizontal coordinates without any sparsity assumption on the structure group or any restriction on the differential Galois group.

Sections~\ref{sec:1}--\ref{sec:3} contain the necessary background on principal connections. The two Ax--Schanuel theorems are stated in Section~\ref{sec:4}, and the two proofs of Ax's theorem are given in Section~\ref{sec:5}.

The paper also contains three appendices, which may be read independently of each other. In Appendix~\ref{sec:app} we deduce Ax's analytic intersection theorem from the theorem of BCFN and explain how it can be used in our first proof. Appendix~\ref{sec:disp} introduces algebraic displacement, the common hypothesis of Theorems~\ref{thm:displacement} and~\ref{thm:formal-orbit}. Finally, in Appendix~\ref{sec:gm} we return to the two projections considered in the introduction and explain their rather different relationship with the Gauss--Manin connection.

\smallskip
\noindent\textit{Acknowledgement.} I thank Jakub Gogolok for asking how the two principal connections considered in this paper are related to the Gauss--Manin connection. His question led to Appendix~\ref{sec:gm}.

\addtolength{\abovedisplayskip}{3pt}
\addtolength{\belowdisplayskip}{3pt}

\section{Algebraic connections and principal connections}\label{sec:1}
Unless otherwise stated, we work over the field of complex numbers. For a systematic treatment of principal bundles and connections in the \(C^\infty\) category, we refer the reader to \cite[Chapter~I, \S5 and Chapter~II]{KN} and \cite[\S\S27--28 and~30]{Tu}. For algebraic principal bundles, see \cite[\S2]{Ser}. In the algebraic setting, we follow the terminology and conventions of \cite[\S2.1]{BCFN}. Our aim in Sections~\ref{sec:1}--\ref{sec:3} is to introduce the notions needed in this paper and to illustrate each of them by means of the same elementary example.

We begin with the projection and the right action
\[
 \pi\colon P=\mathbb A^1\times\Gm\longrightarrow Y=\mathbb A^1,\quad
 (x,u)\longmapsto x,\qquad (x,u)\cdot g=(x,ug).
\]
Here \(u,g\in\C^\times\). Two points \((x,u),(x,u')\) in the same fibre differ by a unique group element \(g=u'/u\). This element depends algebraically on the pair of points.

In general, a \emph{right principal \(G\)-bundle} for a complex algebraic group \(G\) consists of a smooth surjective morphism \(\pi:P\to Y\) and a right algebraic \(G\)-action preserving \(\pi\) such that
\[
 P\times G\xrightarrow{\sim}P\times_Y P,\qquad (p,g)\longmapsto(p,p\cdot g)
\]
is an isomorphism. Thus the action is free and transitive on each fibre. In our example \(P\) is the trivial principal \(\Gm\)-bundle. More generally, over a product \(Y\times G\) the inverse map takes \(((y,h),(y,h'))\) to \(((y,h),h^{-1}h')\).

To introduce connections we first consider a smooth morphism \(\pi:P\to Y\) of smooth algebraic varieties. We have the exact sequence of vector bundles over \(P\)
\[
  0\longrightarrow T(P/Y)\longrightarrow TP
   \xrightarrow{\dd\pi}\pi^*TY\longrightarrow 0,
\]
where \(T(P/Y)=\ker(\dd\pi)\) is the \emph{vertical bundle} of \(\pi\).

An \emph{algebraic connection} on \(\pi\) is a splitting, i.e.\ a morphism of vector bundles over \(P\)
\[
 \nabla\colon\pi^*TY\longrightarrow TP,\qquad
       \dd\pi\circ\nabla=\mathrm{id}_{\pi^*TY}.
\]
For \(p\in P\) and \(v\in T_{\pi(p)}Y\), its value \(\nabla_{v,p}\in T_pP\) is the \emph{horizontal lift} of \(v\) at \(p\). It satisfies \(\dd\pi_p(\nabla_{v,p})=v\). On a principal bundle a connection is \emph{principal} if it is \(G\)-equivariant, i.e.\ if for every \(g\in G\)
\[
 \nabla_{v,p\cdot g}=\dd(R_g)_p(\nabla_{v,p}),\qquad R_g(p)=p\cdot g .
\]

The splitting \(\nabla\) selects a complement to \(T(P/Y)\), the \emph{horizontal distribution} \(H_\nabla=\operatorname{im}(\nabla)\). Thus
\[
 TP=H_\nabla\oplus T(P/Y).
\]
To obtain the horizontal component of a tangent vector, we project it to the base and lift it back. Subtracting this component gives the vertical one. The two projections are
\[
 \begin{aligned}
 \operatorname{pr}_{\mathrm{hor}}&\colon TP\longrightarrow H_\nabla,
     & w&\longmapsto(\nabla\circ\dd\pi)(w),\\
 \operatorname{pr}_{\mathrm{ver}}&\colon TP\longrightarrow T(P/Y),
     & w&\longmapsto w-(\nabla\circ\dd\pi)(w).
 \end{aligned}
\]
Whether a tangent vector is vertical depends only on \(\pi\), whereas horizontality depends on the choice of \(\nabla\). In general, both components depend on the choice of \(\nabla\). If \(w\) is vertical, however, its decomposition is always \(w=0+w\). When necessary, we will use the terms \emph{\(\pi\)-vertical} and \emph{\(\nabla\)-horizontal} to emphasize these dependencies.

Local sections of \(H_\nabla\) are called \emph{horizontal vector fields}. A connection is \emph{flat} if \(H_\nabla\) is \emph{involutive}, i.e.\ if the Lie bracket of any two local horizontal vector fields is again horizontal. Equivalently, horizontal lifts preserve Lie brackets. For a local vector field \(D\) on \(Y\) the lift is defined by \((\nabla_D)_p=\nabla_{D_{\pi(p)},p}\). The criterion is
\[
 \nabla_{[D_1,D_2]}=[\nabla_{D_1},\nabla_{D_2}]
 \qquad\text{for all local fields \(D_1,D_2\) on \(Y\).}
\]
Indeed, the bracket on the right projects to \([D_1,D_2]\), so if horizontal it must equal the unique lift on the left. Conversely, lifts of a local frame of \(TY\) form a frame of \(H_\nabla\). The Leibniz rule for brackets then gives involutivity.

We now use these definitions to determine all principal connections on the trivial \(\mathbb G_m\)-bundle over \(\mathbb A^1\).
For \(\pi(x,u)=x\), the coordinates \(x,u\) give \(TY=Y\times\mathbb A^1\) and \(TP=P\times\mathbb A^2\). A point of \(TP\) has coordinates \((x,u,a,b)\), where \(a,b\) are the tangent coordinates. A tangent vector to \(Y\) must be paired with the point of \(P\) at which we want to lift it. This explains the pullback in
\[
 T(P/Y)=P\times(\{0\}\times\mathbb A^1),\qquad
 \pi^*TY=P\times_Y TY=P\times\mathbb A^1 .
\]
All three bundles have base \(P\). The sequence becomes
\[
 0\longrightarrow P\times\mathbb A^1\xrightarrow{\ j\ }
 P\times\mathbb A^2\xrightarrow{\ \dd\pi\ }P\times\mathbb A^1\longrightarrow 0,
\]
where \(j(x,u,b)=(x,u,0,b)\) and \(\dd\pi(x,u,a,b)=(x,u,a)\). The kernel of the projection is exactly the image of \(j\).

The first tangent coordinate of the lift of \(a\) must be \(a\) itself, and the second must be linear in \(a\). Hence every splitting has the form
\[
 \nabla(x,u,a)=(x,u,a,\lambda(x,u)a),\qquad
 \lambda\in\mathcal O(P)=\C[x,u,u^{-1}].
\]

Which of these splittings are principal? The right action sends \(u\) to \(ug\), so its differential is
\[
 \dd R_g(x,u,a,b)=(x,ug,a,gb).
\]
The two ways of lifting and translating give
\[
 \begin{aligned}
 \nabla(x,ug,a)&=(x,ug,a,\lambda(x,ug)a),\\
 \dd R_g\big(\nabla(x,u,a)\big)&=(x,ug,a,g\lambda(x,u)a).
 \end{aligned}
\]
They agree for all \(a\) exactly when \(\lambda(x,ug)=g\lambda(x,u)\). For example, the splitting with \(\lambda=1\) fails this test. Setting \(u=1\) in the condition gives \(\lambda(x,g)=g\lambda(x,1)\). We set \(A(x)=\lambda(x,1)\in\C[x]\). Then \(\lambda(x,u)=uA(x)\), and conversely every such function satisfies the condition. Thus the algebraic principal connections on this bundle are precisely
\[
 \nabla_A(x,u,a)=(x,u,a,uA(x)a),\qquad A\in\C[x].
\]

All these connections are flat. Indeed, the horizontal distribution \(H_{\nabla_A}\) is generated by the horizontal lift of the coordinate field,
\[
 D_A=(\nabla_A)_{\partial_x}=\partial_x+uA(x)\partial_u.
\]
Any two local horizontal fields have the form \(fD_A,gD_A\) for local regular functions \(f,g\) on \(P\). Their bracket is horizontal since
\[
 [fD_A,gD_A]=\big(fD_A(g)-gD_A(f)\big)D_A .
\]
The same argument shows that \emph{every connection over a smooth curve is flat}, since its horizontal distribution has rank one.

\section{Differential forms and principal connections}\label{sec:2}
A connection lifts a tangent vector from the base. Its form takes a tangent vector in the total space and records its vertical component in group coordinates. These two operations split the same exact sequence at opposite ends.

\subsection{The structure form and the Maurer--Cartan form}\label{part:2.1}
Let \(\pi:P\to Y\) be a right principal \(G\)-bundle over a smooth complex algebraic variety \(Y\). We set
\[
  \mathfrak g:=T_eG.
\]
This is the underlying vector space of the Lie algebra of \(G\). For the moment, we will only need its vector space structure. For the construction of the structure form and the connection form we follow \cite[\S2.4]{BCFN}.

Before introducing a connection on \(P\), we will construct a canonical \(\mathfrak g\)-valued differential form on the fibres of \(\pi\), called the \emph{structure form} of the principal bundle. Differentiating \(R(p,g)=p\cdot g\) in the group variable at the identity gives
\[
 \dd_2R\colon P\times\mathfrak g\xrightarrow{\sim}T(P/Y),\qquad
 (p,\xi)\longmapsto \xi^\#_p:=\dd(R(p,-))_e(\xi).
\]
Indeed, for each \(p\) the orbit map \(g\mapsto p\cdot g\) is an isomorphism \(G\to P_{\pi(p)}\) by Section~\ref{sec:1}. Its differential identifies \(\mathfrak g\) with the vertical tangent space at \(p\). We define
\[
 \omega:=\operatorname{pr}_2\circ(\dd_2R)^{-1}\colon T(P/Y)\longrightarrow\mathfrak g.
\]
At every \(p\in P\), we have \(\omega_p(\xi^\#_p)=\xi\). The map \(\omega\) is regular on all of \(T(P/Y)\) and linear on each vertical tangent space. Thus it is a global \(\mathfrak g\)-valued one-form on \(P\) relative to \(Y\).

To describe \(\omega\) on a fibre, we first recall the corresponding form on \(G\). We write \(L_g\) for left translation by \(g\). The \emph{left Maurer--Cartan form} of \(G\) is the \(\mathfrak g\)-valued one-form
\[
 \theta_G\colon TG\longrightarrow\mathfrak g,\qquad (\theta_G)_g=\dd(L_{g^{-1}})_g\quad(g\in G).
\]
It translates tangent vectors back to the identity. Differentiating the identity \(L_{(hg)^{-1}}\circ L_h=L_{g^{-1}}\) shows that \(L_h^*\theta_G=\theta_G\). For the additive group, translation has derivative \(1\). For the multiplicative group, translation by \(u^{-1}\) multiplies the tangent coordinate by \(u^{-1}\). Thus
\[
 \theta_{\Ga}=\dd x,\qquad \theta_{\Gm}=\frac{\dd u}{u}.
\]

For a fixed \(p\in P\), the orbit map \(a_p:G\to P_{\pi(p)}\), \(g\mapsto p\cdot g\), identifies \(G\) with the fibre through \(p\). Then
\[
 a_p^*\big(\omega|_{P_{\pi(p)}}\big)=\theta_G.
\]
Indeed, \(a_p\circ L_g=a_{p\cdot g}\). Differentiating at the identity shows that
\[
 \dd(a_p)_g\big(\dd(L_g)_e(\xi)\big)=\xi^\#_{p\cdot g}.
\]
Applying \(\omega\) returns \(\xi\), which is precisely the value of \((\theta_G)_g\) on \(\dd(L_g)_e(\xi)\). These vectors exhaust \(T_gG\). This explains why a right principal action leads to a left-invariant form in a fibre coordinate.

In our example \(\mathfrak g=\Lie(\Gm)=\C\). Differentiating \(g\mapsto ug\) at \(g=1\) sends \(\xi\) to \(u\xi\), so
\[
 \dd_2R(x,u,\xi)=(x,u,0,u\xi),\qquad
 \omega(x,u,0,b)=b/u,\qquad \omega=\frac{\dd_{P/Y}u}{u}.
\]

The subscript \(P/Y\) records that this differential acts only on vectors tangent to a fibre. Extending it to all tangent vectors will require a choice.

\subsection{The connection form}\label{part:2.2}
The structure form is defined only on vertical tangent vectors. A connection allows us to extend it to all tangent vectors in a canonical way. Given a principal connection \(\nabla\), its \emph{connection form} is the unique global \(\mathfrak g\)-valued one-form on \(P\)
\[
 \Omega_\nabla\colon TP\longrightarrow\mathfrak g
 \quad\text{such that}\quad
 \Omega_\nabla|_{T(P/Y)}=\omega,\quad \Omega_\nabla|_{H_\nabla}=0.
\]
Indeed, the two summands of \(TP=H_\nabla\oplus T(P/Y)\) determine the form completely. Its value on any tangent vector is given by the composite
\[
 TP\xrightarrow{\ \operatorname{pr}_{\mathrm{ver}}\ }T(P/Y)\xrightarrow{\ \omega\ }\mathfrak g,\qquad
 \Omega_\nabla=\omega\circ(\mathrm{id}_{TP}-\nabla\circ\dd\pi).
\]
For a tangent vector \(v\in T_pP\), this means that we subtract the horizontal lift of its projection before applying the structure form,
\[
 (\Omega_\nabla)_p(v)=\omega_p\big(v-\nabla_{\dd\pi_p(v),p}\big).
\]
The restriction of \(\omega\) to each vertical tangent space is an isomorphism, so
\(\ker\Omega_\nabla=H_\nabla\). Thus the connection form recovers the horizontal distribution.

All three forms below are global and algebraic. Each map is linear on the fibres of the indicated vector bundle.
\par
\begingroup\centering
\renewcommand{\arraystretch}{1.32}
\begin{tabular*}{.98\linewidth}{@{\extracolsep{\fill}}llll@{}}
\hline
\textbf{Form}&\textbf{Map}&\textbf{Differentials}&\textbf{Depends on \(\nabla\)?}\\
\hline
Left Maurer--Cartan&\(\theta_G\colon TG\longrightarrow\mathfrak g\)&Over \(\C\)&No\\
Structure&\(\omega\colon T(P/Y)\longrightarrow\mathfrak g\)&Relative to \(Y\)&No\\
Connection&\(\Omega_\nabla\colon TP\longrightarrow\mathfrak g\)&Over \(\C\)&Yes\\
\hline
\end{tabular*}
\par\endgroup\vspace{5pt}

We can now interpret \(\nabla\) and \(\Omega_\nabla\) as two splittings of the same exact sequence. We write \(i\) for the infinitesimal action \(\dd_2R\) followed by the inclusion of \(T(P/Y)\) in \(TP\). The sequence of Section~\ref{sec:1} now reads
\[
 0\longrightarrow P\times\mathfrak g \xrightarrow{\ i\ }TP
       \xrightarrow{\ \dd\pi\ }\pi^*TY\longrightarrow0.
\]
The right splitting is the lift \(\nabla\). Retaining the base point in the target of the one-form gives the left splitting, a morphism of vector bundles
\[
 r\colon TP\longrightarrow P\times\mathfrak g,\qquad
 v_p\longmapsto(p,(\Omega_\nabla)_p(v_p)).
\]
Because \(\Omega_\nabla(\xi^\#)=\xi\), we have \(r\circ i=\mathrm{id}\). The two splittings are related by
\[
 \underbrace{i\circ r}_{\text{vertical projection}}
       +\underbrace{\nabla\circ\dd\pi}_{\text{horizontal projection}}
       =\mathrm{id}_{TP}.
\]
Conversely, given a left splitting \(r\), the map \(\mathrm{id}_{TP}-i\circ r\) projects onto \(\ker r\) along the vertical bundle. This recovers the right splitting by inverting \(\dd\pi\) on \(\ker r\).

We now compute the connection form in our example. For the connection \(\nabla_A\) of Section~\ref{sec:1}, projecting to the base and lifting back gives
\[
 \begin{aligned}
 \operatorname{pr}_{\mathrm{hor}}(x,u,a,b)&=(x,u,a,uA(x)a),\\
 \operatorname{pr}_{\mathrm{ver}}(x,u,a,b)&=(x,u,0,b-uA(x)a).
 \end{aligned}
\]
Applying the structure form of \secref{2.1} to the second vector gives
\[
 \Omega_A(x,u,a,b)=\frac{b-uA(x)a}{u},\qquad
 \Omega_A:=\Omega_{\nabla_A}=\frac{\dd u}{u}-A(x)\,\dd x.
\]

This is the scalar case of \cite[Example~2.8]{BCFN}. The factor \(1/u\) converts the vertical tangent coordinate into the corresponding element of \(T_1\Gm\).

To make sense of the subtraction in this formula, let \(\pi_1,\pi_2\) be the projections of \(P=\mathbb A^1\times\Gm\) onto its two factors. The form \(A(x)\,\dd x\) is defined on the base, and \(\dd u/u=\theta_{\Gm}\) on the group. We pull both forms back to \(P\) and obtain
\[
 \Omega_A=\pi_2^*\!\left(\frac{\dd u}{u}\right)
                 -\pi_1^*\!\left(A(x)\,\dd x\right).
\]
We usually suppress both pullbacks and write \(\Omega_A=\dd u/u-A(x)\,\dd x\).
\par
At \(p=(x,u)\) the product structure gives
\[
 T_pP=T_x\mathbb A^1\oplus T_u\Gm,\qquad v=a\partial_x+b\partial_u=(a,b).
\]
Since \(\dd(\pi_1)_p(v)=a\) and \(\dd(\pi_2)_p(v)=b\), we have
\[
 (\pi_1^*\dd x)_p(v)=a,\qquad
 \left(\pi_2^*\frac{\dd u}{u}\right)_p(v)=\frac bu,\qquad
 (\Omega_A)_p(v)=\frac bu-A(x)a.
\]
In terms of derivations, \((\dd h)_p(v)=v(h)\). In particular, \(v(x)=a\) and \(v(u)=b\).

Let us compare the product decomposition (given by the trivial connection \(\nabla_0\)) with the one given by \(\nabla_A\).
\[
 \begin{array}{@{}r@{\qquad}c@{\;=\;}c@{\;+\;}c@{}}
 \nabla_0 & (a,b) & (a,0) & (0,b)\\
 \nabla_A & (a,b) & \underbrace{(a,uA(x)a)}_{\text{horizontal}}
                   & \underbrace{(0,b-uA(x)a)}_{\text{vertical}}
 \end{array}
\]
\begin{enumerate}
\item[(i)] The horizontal lines \(\C(1,0)\) and \(H_p=\C(1,uA(x))\) differ exactly when \(A(x)\ne0\).
\item[(ii)] The vertical space \(T_p(P/Y)=\{0\}\times\C\) is the same for both connections.
\item[(iii)] The vertical components of \(v\) differ exactly when \(aA(x)\ne0\), since \(u\ne0\).
\end{enumerate}

On the common vertical space, \(\pi_1^*(A(x)\,\dd x)\) vanishes and \(\pi_2^*(\dd u/u)\) restricts to \(\omega\). Applying \(\omega_p\) to the vertical component for \(\nabla_A\) gives \((\Omega_A)_p(v)=(b-uA(x)a)/u\), so \(\ker(\Omega_A)_p=H_p\).
\par\medskip
\noindent\begin{minipage}[c]{.40\linewidth}
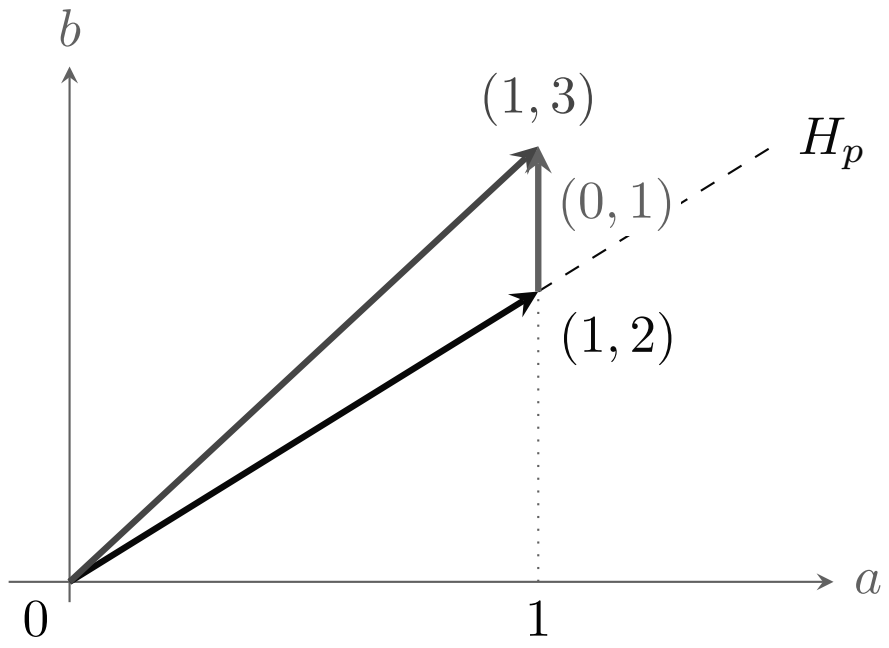
\centering
\begin{tikzpicture}[x=3.10cm,y=.96cm,>=stealth,font=\small]
\draw[muted,->] (-.13,0)--(1.63,0) node[right] {\(a\)};
\draw[muted,->] (0,-.14)--(0,3.55) node[above] {\(b\)};
\draw[muted,thin,dotted] (1,0) -- (1,2);
\draw[sea,thin,dashed] (1,2)--(1.51,3.02) node[right] {\(H_p\)};
\draw[very thick,sea,->] (0,0)--(1,2);
\draw[very thick,ink,->] (0,0)--(1,3);
\draw[very thick,muted,->] (1,2)--(1,3) node[pos=.60,right=2pt,fill=white,inner sep=1pt] {\((0,1)\)};
\node[below right,sea] at (1,2) {\((1,2)\)};
\node[above,ink] at (1,3) {\((1,3)\)};
\node[below] at (1,0) {\(1\)};
\node[below left] at (0,0) {\(0\)};
\end{tikzpicture}
\end{minipage}\hfill
\begin{minipage}[c]{.57\linewidth}
In the diagram we take \(A=1\).
At \(p=(\log 2,2)\), the vertical component of \((1,3)\) is \((0,3)\) for \(\nabla_0\). For \(\nabla_1\) the diagram shows
\[
 (1,3)=(1,2)+(0,1).
\]
The horizontal lift of \(\partial_x\) is \((1,2)\). For the vertical component \((0,1)\) we have \(2\xi=1\), so
\[
 (\Omega_1)_p(1,3)=\tfrac32-1=\tfrac12 .
\]
\end{minipage}
\par\medskip
\subsection{Principal connections and flatness in terms of differential forms}\label{part:2.3}
We return to a general right principal \(G\)-bundle \(\pi:P\to Y\). Which one-forms arise from principal connections? For a global algebraic \(\mathfrak g\)-valued one-form \(\alpha\) on \(P\), the first condition is
\begin{equation}\label{eq:structure}
  \alpha|_{T(P/Y)}=\omega .
\end{equation}
It says exactly that \(r_\alpha(v_p)=(p,\alpha_p(v_p))\) is a left splitting, since \(i(p,\xi)=\xi^\#_p\). Hence such forms correspond bijectively to algebraic connections. Explicitly,
\[
 \nabla_\alpha=(\dd\pi|_{\ker\alpha})^{-1}\colon\pi^*TY\longrightarrow\ker\alpha\subseteq TP.
\]
To obtain a \emph{principal} connection we need one more condition,
\begin{equation}\label{eq:covariance}
  R_g^*\alpha=\Ad_{g^{-1}}\circ\alpha\qquad (g\in G).
\end{equation}
Here \(\Ad_g\) is the differential of \(h\mapsto ghg^{-1}\) at \(e\). We check \eqref{eq:covariance} on both summands of \(TP\).

The inverse in \eqref{eq:covariance} comes from the right action. Differentiating \((p\cdot h)\cdot g=(p\cdot g)\cdot(g^{-1}hg)\) at \(h=e\) gives
\[
 \dd(R_g)_p(\xi^\#_p)=(\Ad_{g^{-1}}\xi)^\#_{p\cdot g}.
\]
Thus \eqref{eq:structure} gives \eqref{eq:covariance} on vertical vectors. On \(\ker\alpha\), \eqref{eq:covariance} means that \(R_g\) preserves the horizontal distribution, equivalently that the unique horizontal lifts are equivariant.

We can now describe all principal connections on a product \(P=Y\times G\). For the standard section \(s(y)=(y,e)\) we set \(\eta=-s^*\Omega_\nabla\), a \(\mathfrak g\)-valued one-form on \(Y\). At \((y,g)\) a tangent vector has the form \((v,w)\in T_yY\oplus T_gG\). By \secref{2.1} the vertical summand contributes \((\theta_G)_g(w)\). For the other summand, \((v,0)=\dd(R_g)_{(y,e)}(\dd s_y(v))\), so condition \eqref{eq:covariance} gives
\[
 (\Omega_\nabla)_{(y,g)}(v,w)
 =(\theta_G)_g(w)-\Ad_{g^{-1}}\!\big(\eta_y(v)\big).
\]
Conversely, every regular \(\eta\) gives a principal connection form this way. The vertical restriction is the structure form. Equivariance follows from
\[
 R_h^*\theta_G=\Ad_{h^{-1}}\theta_G,\qquad
 \Ad_{(gh)^{-1}}=\Ad_{h^{-1}}\Ad_{g^{-1}}.
\]
The first identity follows by differentiating \(L_{(gh)^{-1}}\circ R_h\) at \(g\), since this map is \(L_{g^{-1}}\) followed by conjugation by \(h^{-1}\). For commutative \(G\) this gives \(\Omega_\nabla=\pi_2^*\theta_G-\pi_1^*\eta\), with \(\eta=A(x)\,\dd x\) in \secref{2.2}.

These two conditions also give the classification in Section~\ref{sec:1} directly. On \(\mathbb A^1\times\Gm\) every regular one-form has the form
\[
 \alpha=f(x,u)\frac{\dd u}{u}+h(x,u)\,\dd x,\qquad
 f,h\in\C[x,u,u^{-1}].
\]
Condition \eqref{eq:structure} gives \(f=1\). Since \(\Gm\) is commutative, \(\Ad_g\) is the identity. Both \(\dd u/u\) and \(\dd x\) are invariant under \(R_g\), so \eqref{eq:covariance} reduces to \(h(x,ug)=h(x,u)\). Hence \(h(x,u)=-A(x)\) for a unique polynomial \(A\). The kernel condition \(b/u-A(x)a=0\) gives precisely the lift \(\nabla_A\) of Section~\ref{sec:1}.

We have characterized the forms arising from principal connections. Which of these connections are flat?
We now use the Lie bracket on \(\mathfrak g\). For a form satisfying \eqref{eq:structure} and \eqref{eq:covariance}, flatness is equivalent to
\begin{equation}\label{eq:curvature}
 K:=\dd\alpha+\tfrac12[\alpha,\alpha]=0.
\end{equation}
Here \(\tfrac12[\alpha,\alpha](v,w)=[\alpha(v),\alpha(w)]_{\mathfrak g}\). Why does this test involutivity? First, \(K\) vanishes whenever one argument is vertical. Indeed, we differentiate \eqref{eq:covariance} at \(g=e\) in the direction \(\xi\). On the left this gives the Lie derivative along the fundamental vertical field \(\xi^\#\). On the right the differential of \(g\mapsto\Ad_{g^{-1}}\) at \(e\) sends \(\xi\) to \(-\operatorname{ad}_\xi\), where \(\operatorname{ad}_\xi(\eta)=[\xi,\eta]\). Thus \(\mathcal L_{\xi^\#}\alpha=-[\xi,\alpha]\). By Cartan's identity and \eqref{eq:structure},
\[
 \iota_{\xi^\#}\dd\alpha
   =\mathcal L_{\xi^\#}\alpha-\dd(\alpha(\xi^\#))
   =-[\xi,\alpha],
\]
which cancels the bracket term. Here \(\iota_{\xi^\#}\) inserts the vector field in the first slot. For horizontal fields \(D_1,D_2\) the formula for the exterior derivative gives
\[
 K(D_1,D_2)=\dd\alpha(D_1,D_2)=-\alpha([D_1,D_2]).
\]
This last bracket is a bracket of vector fields on \(P\). Thus \eqref{eq:curvature} holds exactly when horizontal fields are closed under brackets. In our example the Lie algebra bracket is zero, and
\[
 \dd\Omega_A=\dd(u^{-1})\wedge\dd u-A'(x)\,\dd x\wedge\dd x=0.
\]
We recover the flatness of every \(\nabla_A\) directly from its form. Taking the principal bundle \(G\to\{\mathrm{pt}\}\), whose connection form is \(\theta_G\), gives the Maurer--Cartan equation \(\dd\theta_G=-\tfrac12[\theta_G,\theta_G]\) for the group itself.

\section{Horizontal leaves and horizontal trivializations}\label{sec:3}
Let \(\pi:P\to Y\) be a right principal \(G\)-bundle over a smooth complex algebraic variety \(Y\). Throughout this section, we fix a flat algebraic principal connection \(\nabla\) on \(P\) and denote its connection form by \(\Omega\). Unless otherwise specified, horizontality will always refer to \(\nabla\).

The notions of horizontal curves, horizontal leaves, horizontal foliations and local parallel transport make sense for arbitrary flat connections on smooth morphisms. They do not require a principal bundle structure. The latter will become particularly important when we introduce the group coordinate associated with a horizontal trivialization in \secref{3.2}.

We now pass to complex analytic geometry. We write \(P^{\an}\) and \(Y^{\an}\) for the corresponding complex manifolds. We keep the notation \(\pi\) for the holomorphic projection and \(H_\nabla\) for the induced holomorphic distribution.

\subsection{Horizontal curves and horizontal leaves}\label{part:3.1}
Let \(\Delta\subseteq\C\) be an open disk. By a \emph{holomorphic curve} in \(P^{\an}\) we mean a holomorphic map
\[
 \gamma:\Delta\longrightarrow P^{\an}.
\]
Its \emph{velocity} at \(s\in\Delta\) is the tangent vector
\[
 \gamma'(s)=\dd\gamma_s(\partial_s)\in T_{\gamma(s)}P^{\an}.
\]
We say that \(\gamma\) is \emph{horizontal} if
\[
 \gamma'(s)\in(H_\nabla)_{\gamma(s)}\qquad\text{for every }s\in\Delta.
\]
Since the kernel of the connection form is precisely \(H_\nabla\),
\[
 \gamma\text{ is horizontal}\quad\Longleftrightarrow\quad
 \gamma^*\Omega=0.
\]
Indeed, \(\gamma^*\Omega\) evaluated on \(\partial_s\) is \(\Omega_{\gamma(s)}(\gamma'(s))\). Equivalently, \(\gamma'(s)\) is the horizontal lift of the velocity of the projected curve \(\pi\circ\gamma\).

A \emph{horizontal leaf} is a maximal connected immersed complex submanifold \(L\) of \(P^{\an}\) satisfying \(T_pL=(H_\nabla)_p\) at every \(p\in L\). Why do such leaves exist through every point for a flat connection? A local algebraic frame of \(H_\nabla\) is also a holomorphic frame, and the Leibniz rule extends involutivity to local holomorphic sections. The holomorphic Frobenius theorem now gives local integral manifolds, which fit together to give the unique maximal leaf through each point.

The splitting shows that
\[
 \dd(\pi|_L)_p\colon T_pL=(H_\nabla)_p\xrightarrow{\sim}T_{\pi(p)}Y^{\an}.
\]
Thus \(\pi|_L\) is a local biholomorphism by the inverse function theorem. In a bundle chart a small piece of the leaf is a graph over the base.

We return to our example with \(\nabla=\nabla_A\), where \(A\in\C[x]\) is arbitrary but fixed. For \(\gamma(s)=(x(s),u(s))\) we obtain
\[
 \gamma^*\Omega_A=\left(\frac{u'(s)}{u(s)}-A(x(s))x'(s)\right)\dd s .
\]
Thus horizontality means \(u'(s)=u(s)A(x(s))x'(s)\). For a graph over the base we take \(s=x\) and obtain \(u'(x)=u(x)A(x)\).

To find the whole leaf, we set \(F(x)=\int_0^x A(s)\,\dd s\). This is the polynomial primitive with \(F(0)=0\). Along any horizontal curve,
\[
 \frac{\dd}{\dd s}\big(u(s)e^{-F(x(s))}\big)
  =e^{-F(x(s))}\big(u'(s)-u(s)A(x(s))x'(s)\big)=0 .
\]
Thus \(ue^{-F(x)}\) is locally constant on a leaf, hence constant by connectedness. Conversely, each level set
\[
 L_c=\{(x,ce^{F(x)}):x\in\C\},\qquad c\in\C^\times,
\]
is a connected horizontal graph. It is maximal since every connected horizontal extension would have the same constant \(c\) and would lie in this very level set.
\par\smallskip

\phantomsection\label{leaf-table}
The leaf indexed by \(c\in\C^\times\) passes through \((0,c)\).
\par\nobreak\vspace{6pt}
\begingroup
\renewcommand{\arraystretch}{1.37}
\centering
\begin{tabular*}{.96\linewidth}{@{\extracolsep{\fill}}ccc@{}}
\hline
\(\boldsymbol{A(x)}\)&\textbf{Horizontal equation}&\textbf{Horizontal leaves}\\
\hline
\(0\)&\(\dd u=0\)&\(u=c\)\\
\(1\)&\(\dd u/u=\dd x\)&\(u=ce^x\)\\
\(2x\)&\(\dd u/u=2x\,\dd x\)&\(u=ce^{x^2}\)\\
\(A(x)\)&\(\dd u/u=A(x)\,\dd x\)&\(u=c\exp\!\big(\int_0^x A(s)\,\dd s\big)\)\\[4pt]
\hline
\end{tabular*}
\par\endgroup
\par\medskip
From now on, whenever we return to our example, we take \(A=1\). We call \(\nabla_1\) the \emph{exponential connection}.

\begin{figure}[htbp]
\centering
\begin{tikzpicture}[x=4.2cm,y=1.05cm,>=stealth,font=\small]
\begin{scope}
\clip (-1.30,0) rectangle (1.49,4.0);
\foreach \c in {.125,.21,.33,.48,.68,1.43,1.95,2.7,3.8,5.3,7.3,10.2}
  \draw[black!38,line width=.44pt,domain=-1.3:1.49,samples=60] plot (\x,{\c*exp(\x)});
\draw[black,line width=1.25pt,domain=-1.3:1.49,samples=60] plot (\x,{exp(\x)});
\end{scope}
\draw[muted,->] (-1.33,0)--(1.59,0) node[right] {\(x\)};
\draw[muted,->] (0,-.06)--(0,4.22) node[above] {\(u\)};
\draw[black,densely dashed] (.693147,0)--(.693147,4.02) node[above] {\(\pi^{-1}(x_0)\)};
\fill (.693147,2) circle (1.8pt);
\fill (0,1) circle (1.8pt);
\node[below] at (.693147,0) {\(x_0\)};
\node[below] at (0,0) {\(0\)};
\draw[thin] (-.05,1.04)--(-.32,1.57) node[left,fill=white,inner sep=2pt] {\((0,c)\)};
\draw[thin] (.72,1.97)--(.93,1.68) node[right,fill=white,inner sep=2pt] {\(p=(x_0,u_0)\)};
\node[above left,fill=white,inner sep=1pt] at (1.1,3.08) {\(L_c\)};
\end{tikzpicture}
\caption{The leaves \(u=ce^x\) on the real slice \(x\in\mathbb R,\ u>0\). The leaf through \(p\) meets the fibre over zero at height \(c=u_0e^{-x_0}\).}
\label{fig:leaves}
\end{figure}
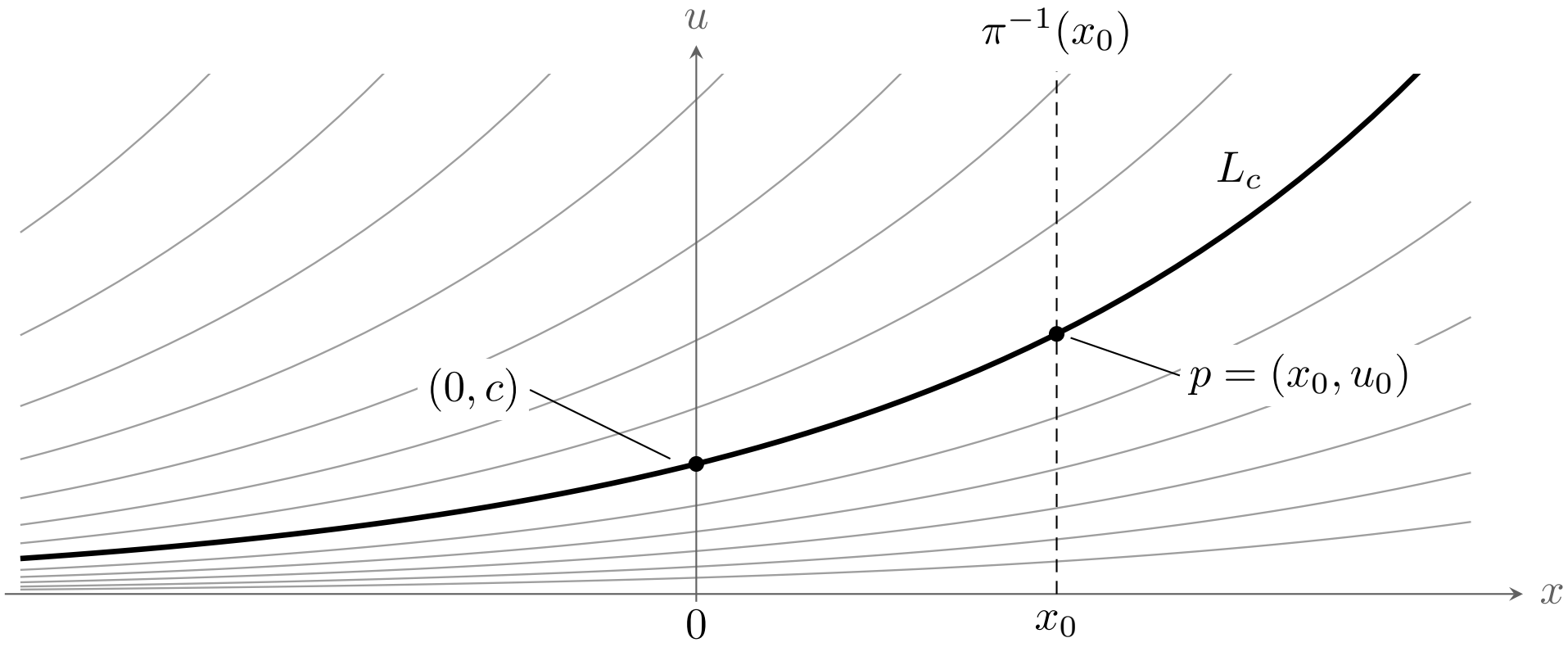

The family of all horizontal leaves forms a \emph{foliation} of \(P^{\an}\). In our example, every point \((x,u)\) belongs to precisely one horizontal leaf, namely \(L_c\), where \(c=ue^{-x}\) (see Figure~\ref{fig:leaves}). Moreover, each horizontal leaf meets each fibre of \(\pi\) in exactly one point. This last property need not hold in general.

\subsection{Horizontal sections and horizontal trivializations}\label{part:3.2}
We return to the general situation. For a fixed \(o\in P\), we denote by \(L_o\) the unique horizontal leaf through \(o\).

As observed in \secref{3.1}, the restriction
\[
 \pi|_{L_o}:L_o\longrightarrow Y^{\an}
\]
is a local biholomorphism. Hence, for a sufficiently small connected analytic neighbourhood \(U\) of \(\pi(o)\), we obtain a local inverse
\[
 \sigma:U\longrightarrow L_o\subseteq P^{\an}
\]
satisfying
\[
 \pi\circ\sigma=\mathrm{id}_U,\qquad \sigma(\pi(o))=o,\qquad \sigma^*\Omega=0.
\]
We call \(\sigma\) the \emph{local horizontal section of \(\pi\) through \(o\)}.
Any two such sections agree on a sufficiently small neighbourhood of \(\pi(o)\). For the remainder of this subsection, we keep \(o\), \(U\) and \(\sigma\) fixed.

The section \(\sigma\) induces the \emph{horizontal trivialization}
\[
U\times G^{\an}\longrightarrow\pi^{-1}(U),
\qquad (y,g)\longmapsto\sigma(y)\cdot g.
\]

To describe the inverse of this trivialization, we need to recover the group coordinate of each point. For each \(p\in\pi^{-1}(U)\), the points \(p\) and \(\sigma(\pi(p))\) belong to the same fibre of \(\pi\). Since the action of \(G\) on each fibre is free and transitive, there is a unique group element taking \(\sigma(\pi(p))\) to \(p\).

We thus obtain a map
\[
f:\pi^{-1}(U)\longrightarrow G^{\an}
\]
uniquely determined by the condition
\[
p=\sigma(\pi(p))\cdot f(p).
\]
We call \(f\) the \emph{group coordinate associated with the horizontal trivialization}.

The isomorphism in Section~\ref{sec:1} shows that \(f\) is holomorphic. By construction,
\[
f(\sigma(y)\cdot g)=g.
\]
Hence the inverse of the horizontal trivialization is given by
\[
\pi^{-1}(U)\longrightarrow U\times G^{\an},
\qquad p\longmapsto(\pi(p),f(p)).
\]

With \(e\) denoting the identity of \(G\), we have
\[
f^{-1}(e)=\sigma(U)\subseteq L_o\cap\pi^{-1}(U).
\]
The inclusion can be strict. The same global leaf may return to the trivializing neighbourhood in several local pieces. The section \(\sigma\) selects the piece through \(o\).

The uniqueness of \(f(p)\) gives \(f(p\cdot g)=f(p)g\). Each level set \(f^{-1}(g)=\sigma(U)\cdot g\) is connected and horizontal by equivariance of the distribution. It has the dimension of the base. These sets are exactly the local leaf pieces in this chart. In particular, \(f\) is constant on a neighbourhood of \(o\) in \(L_o\), taken in the intrinsic topology of the leaf.

We can also describe horizontal transport in terms of \(f\). Let \(p=\sigma(y)\cdot g\) and \(y'\in U\). Within this chart, horizontal transport of \(p\) to the fibre over \(y'\) stays in the same local leaf piece. Its unique point above \(y'\) is
\[
 \tau_{y,y'}(p)=\sigma(y')\cdot g=\sigma(y')\cdot f(p).
\]
Thus horizontal transport changes the base point and keeps the group coordinate fixed.

Finally, we express the connection form \(\Omega\) in terms of \(f\). Since \(\sigma\) is horizontal, we have \(\sigma^*\Omega=0\). Thus the product formula of \secref{2.3} applies in the horizontal trivialization \((y,g)\mapsto\sigma(y)\cdot g\) with zero base term. In the original coordinates the projection onto the group factor is \(f\). We obtain
\[
 \Omega|_{\pi^{-1}(U)}=f^*\theta_G=f^{-1}\dd f.
\]
The last expression means that we translate \(\dd f_p(v)\) from \(f(p)\) back to \(e\) by left translation,
\[
 (f^*\theta_G)_p(v)=\dd(L_{f(p)^{-1}})_{f(p)}\big(\dd f_p(v)\big)\in T_eG .
\]

We can also verify this identity directly. The form \(f^*\theta_G\) vanishes on horizontal vectors since \(f\) is constant on local leaves. Differentiating \(f(p\cdot g)=f(p)g\) at \(g=e\) sends \(\xi^\#_p\) to \(\dd(L_{f(p)})_e(\xi)\). Left translation back to \(e\) therefore gives \(\xi\). These two properties characterize \(\Omega\) by \secref{2.2}.

We return to the exponential connection \(\nabla_1\) of \secref{3.1} on the trivial \(\Gm\)-bundle over \(\mathbb A^1\), with \(o=(0,1)\).

The leaf \(L_o=L_1\) is the graph of the exponential. We can take \(U=\C\) because the restriction
\[
  \pi|_{L_o}:L_o\longrightarrow\C,\qquad (x,e^x)\longmapsto x,
\]
is a global biholomorphism, with inverse \(\sigma(x)=(x,e^x)\). Thus the horizontal trivialization and its inverse are defined over the whole base,
\[
 (x,c)\longmapsto(x,ce^x),\qquad (x,u)\longmapsto(x,ue^{-x}).
\]
The algebraic fibre coordinate is \(u\). The horizontal holomorphic coordinate is \(c=f(x,u)=ue^{-x}\). In this case the inclusion \(f^{-1}(e)\subseteq L_o\cap\pi^{-1}(U)\) is an equality,
\[
 f^{-1}(1)=\sigma(\C)=L_o .
\]
The same one-form in these two coordinates is
\[
 \Omega=\frac{\dd u}{u}-\dd x=\frac{\dd c}{c}.
\]
Indeed, \(\dd c=e^{-x}\dd u-ue^{-x}\dd x\). Dividing by \(c=ue^{-x}\) gives the displayed identity directly.

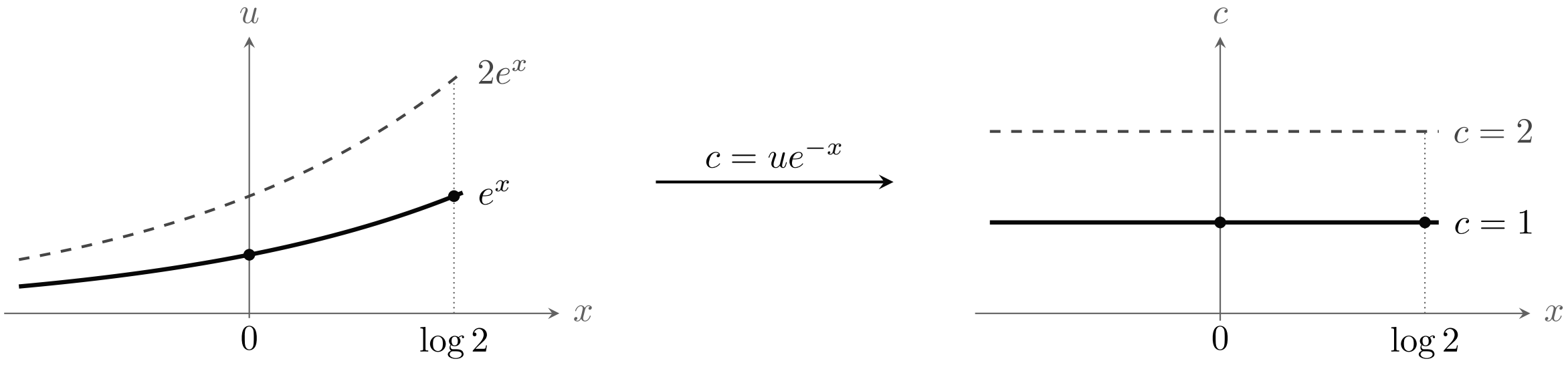
\begin{figure}[htbp]
\centering
\begin{tikzpicture}[font=\small,>=stealth]
\begin{scope}[x=2.92cm,y=.58cm]
\draw[->,muted] (-.83,0)--(1.05,0) node[right] {\(x\)};
\draw[->,muted] (0,-.08)--(0,4.72) node[above] {\(u\)};
\draw[thin,densely dotted,muted] (.693147,0)--(.693147,4);
\draw[ink,thick,dashed,domain=-.78:.723,samples=42] plot (\x,{2*exp(\x)}) node[right] {\(2e^x\)};
\draw[sea,very thick,domain=-.78:.723,samples=42] plot (\x,{exp(\x)}) node[right] {\(e^x\)};
\foreach \xx/\yy in {0/1,.693147/2}{\fill[sea] (\xx,\yy) circle (1.65pt);}
\node[below] at (0,0) {\(0\)};
\node[below] at (.693147,0) {\(\log 2\)};
\end{scope}
\draw[->,thick,sea] (4.02,1.3)--(6.37,1.3) node[midway,above] {\(c=ue^{-x}\)};
\begin{scope}[shift={(9.60,0)},x=2.92cm,y=.90cm]
\draw[->,muted] (-.83,0)--(1.05,0) node[right] {\(x\)};
\draw[->,muted] (0,-.08)--(0,3.04) node[above] {\(c\)};
\draw[thin,densely dotted,muted] (.693147,0)--(.693147,2);
\draw[ink,thick,dashed] (-.78,2)--(.74,2) node[right] {\(c=2\)};
\draw[sea,very thick] (-.78,1)--(.74,1) node[right] {\(c=1\)};
\foreach \xx in {0,.693147}{\fill[sea] (\xx,1) circle (1.65pt);}
\node[below] at (0,0) {\(0\)};
\node[below] at (.693147,0) {\(\log 2\)};
\end{scope}
\end{tikzpicture}
\caption{Horizontal coordinates straighten the leaves. For real \(x\) and \(u>0\), the points \((0,1)\) and \((\log 2,2)\) both have horizontal coordinate \(1\).}
\label{fig:straight}
\end{figure}

In Figure~\ref{fig:straight} the graph \(u=ce^x\) on the left becomes the line of constant height \(c\) on the right. Horizontal transport therefore satisfies
\[
 u_1e^{-x_1}=u_0e^{-x_0},\qquad
 \tau_{x_0,x_1}(x_0,u_0)=(x_1,u_0e^{x_1-x_0}).
\]
In particular, \(f(x,u)\) is the value of \(u\) after transport back to \(0\).

At \((\log 2,2)\) the horizontal lift of \(\partial_x\) is \((1,2)\). Keeping \(u\) fixed instead gives \((1,0)\), with \(\Omega(1,0)=-1\), the logarithmic rate of change of \(c\).

A global horizontal section need not exist. For the projection onto \(u\) considered in \secref{5.3}, a global horizontal section through \((0,1)\) would give a single-valued logarithm on \(\C^\times\).

\section{Two Ax--Schanuel theorems for principal connections}\label{sec:4}
For the exponential connection on \(P=\mathbb A^1\times\Gm\) considered in \secref{3.2}, the horizontal leaves are
\[
 L_c=\{(x,ce^x):x\in\C\},\qquad c\in\C^\times,
\]
and the group coordinate associated with the horizontal trivialization through \((0,1)\) is given by
\[
                       f(x,u)=ue^{-x}.
\]
Each \(L_c\) is Zariski dense in \(P\), since it meets every fibre of the second projection in infinitely many points. Thus \(f\) is constant on each horizontal leaf, but takes all possible values on its Zariski closure.

More generally, suppose that \(W\) is an irreducible analytic subvariety contained in a horizontal leaf of a flat algebraic principal connection and let \(V\) be its Zariski closure. We would like to understand how the group coordinate of a horizontal trivialization varies on \(V\) near a general point of \(W\).

\subsection{Ax--Schanuel for principal connections}\label{part:4.1}
We shall see that the local image of \(V\) is a neighbourhood of the identity in an analytic subgroup of \(G\). How large can this subgroup be?

By a \emph{connected immersed analytic subgroup} \(H\) of \(G\) we mean a connected complex Lie group \(H\subseteq G^{\an}\) whose inclusion is an injective holomorphic group immersion. Neighbourhoods in \(H\) are taken in its intrinsic topology, which may be finer than the topology induced by \(G^{\an}\).

By a \emph{general point} of an irreducible analytic subvariety \(W\) we mean a smooth point of \(W\) belonging to a suitable dense Zariski open subset of its Zariski closure.

In Appendix~\ref{sec:disp} we state a simplified version of the Formal Orbit Theorem (Theorem~\ref{thm:formal-orbit}). We now announce a consequence of its full version. The proof will appear in~\cite{Conn}.

\begin{theorem}[Ax--Schanuel for principal connections]\label{thm:horizontal}
Let \(\nabla\) be a flat algebraic principal connection on a principal \(G\)-bundle \(\pi:P\to Y\) over a smooth complex algebraic variety. Let \(W\) be an irreducible analytic subvariety of an open subset of \(P^{\an}\). Suppose that \(W\) lies in a horizontal leaf and let \(V=\overline W^{\zar}\).

At a general point \(o\) of \(W\), let \(f\) be the group coordinate of the horizontal trivialization through \(o\) as in \secref{3.2}. Then \(f\) maps every sufficiently small open neighbourhood of \(o\) in \(V^{\an}\) onto an open neighbourhood of the identity in a connected immersed analytic subgroup \(H\) of \(G\) satisfying
\begin{equation}\label{eq:rank}
                         \dim H\leqslant\dim V-\dim W.
\end{equation}
\end{theorem}

Let \(\Omega\) be the connection form of \(\nabla\). By \secref{3.2}, \(\Omega=f^*\theta_G\), so \(\dd(f|_V)\) and \(\Omega|_{TV}\) have the same rank on the smooth locus of \(V\) near \(o\). Since \(\Omega\) is algebraic and \(W\) is Zariski dense in \(V\), we may choose \(o\) where this rank is maximal, say \(r\), and hence locally constant. By the holomorphic constant rank theorem \cite[Theorem~1.10]{Ad}, in suitable local coordinates \(f|_V\) has the form
\[
                (z_1,\ldots,z_m)\longmapsto(z_1,\ldots,z_r,0,\ldots,0).
\]
Its local image therefore has dimension \(r\). On a small connected piece of \(W\) through \(o\), the map \(f\) is constant. Indeed, a single leaf meets at most countably many local leaf pieces in a horizontal trivialization, by second countability in its intrinsic topology. Thus the connected image of this piece of \(W\) is a point. It follows that \(T_oW\subseteq\ker\dd(f|_V)_o\), giving
\[
             \dim H=r=\rk_{\C(V)}(\Omega|_{TV})\leqslant\dim V-\dim W.
\]

Why is the local image a neighbourhood in a subgroup? The argument of \cite[Lemmas~3.9--3.10]{BCFN} shows that at general points of \(V\) the image of \(\Omega|_{TV}\) is a fixed Lie subalgebra \(\mathfrak h\) of \(\Lie G\). Thus the tangent spaces of the local image of \(f|_V\), translated to the identity on the left, all coincide with \(\mathfrak h\). The integral manifolds of this distribution are locally pieces of left cosets of the connected immersed subgroup \(H\) with Lie algebra \(\mathfrak h\). Since \(f(o)=e\), we obtain a neighbourhood of \(e\) in \(H\).

To apply Theorem~\ref{thm:horizontal} in \secref{4.2}, we need to identify the Zariski closure of \(H\). For this purpose we recall the definition of the \emph{differential Galois group} \cite[Definition~2.4]{BCFN}. For a flat algebraic principal connection \(\nabla\) over a smooth irreducible base \(Y\), we choose a horizontal leaf \(L\) and set \(Q=\overline L^{\zar}\) in \(P\).
\[
              \Gal(\nabla)=\Gal(Q):=\{g\in G:Q\cdot g=Q\}.
\]
This is an algebraic subgroup of \(G\) by \cite[Lemma~2.3]{BCFN}. Any other leaf is \(L\cdot a\) for some \(a\in G\), and \(\Gal(Q\cdot a)=a^{-1}\Gal(Q)a\). Thus the subgroup is defined up to conjugacy in \(G\). For commutative \(G\) it is independent of the leaf.

For an irreducible algebraic subvariety \(B\subseteq Y\), let \(B^{\sm}\) be its smooth locus. We write \(\nabla_B\) for the pullback of \(\nabla\) to the principal \(G\)-bundle
\[
                  P|_{B^{\sm}}=P\times_Y B^{\sm}\longrightarrow B^{\sm}.
\]
Its horizontal vectors are the horizontal lifts of vectors tangent to \(B^{\sm}\). The structure group is still \(G\), so the stabilizer of the Zariski closure of a leaf in \(P|_{B^{\sm}}\) gives \(\Gal(\nabla_B)\leqslant G\), again up to conjugacy.

In the setting of Theorem~\ref{thm:horizontal} we set \(X=\overline{\pi(W)}^{\zar}\). We have, up to conjugacy,
\begin{equation}\label{eq:gal}
             \overline H^{\zar}=\Gal(\nabla_X)^\circ,
\end{equation}
where \(\circ\) denotes the identity component.

\begin{proof}[Deduction of \eqref{eq:gal} from Theorem~\ref{thm:horizontal}]
Since \(W\) is Zariski dense in \(V\), generic smoothness allows us to choose the point \(o\) of Theorem~\ref{thm:horizontal} so that \(V\to X\) is also a submersion at \(o\). We set \(V_0=V\cap\pi^{-1}(X^{\sm})\). Let \(Q\) be the Zariski closure of the leaf of \(\nabla_X\) through \(o\), with stabilizer \(K=\Gal(Q)\). By \cite[Lemmas~2.2--2.3]{BCFN}, \(Q\to X^{\sm}\) is a principal \(K\)-bundle. A small open piece of \(W\) through \(o\) lies in this leaf and is Zariski dense in \(V\) by the identity principle. Hence \(V_0\subseteq Q\).

Let \(\sigma\) be the horizontal section through \(o\) from \secref{3.2}. For \(p\in V_0\) near \(o\), both \(p\) and \(\sigma(\pi(p))\) belong to \(Q\), so \(f(p)\in K\). By Theorem~\ref{thm:horizontal}, \(K\) contains a neighbourhood of \(e\) in \(H\), hence all of \(H\) by connectedness. Thus \(J:=\overline H^{\zar}\subseteq K^\circ\).

Conversely, the algebraic map
\[
               V_0\times J\longrightarrow Q,\qquad (p,j)\longmapsto p\cdot j
\]
is dominant. Indeed, \(\sigma(\pi(p))=p\cdot f(p)^{-1}\) and \(\pi|_{V_0}\) is a submersion at \(o\), so the image contains an open piece of the restricted leaf. This piece is Zariski dense in \(Q\) by analytic continuation. Near \((o,e)\) the map has the form \((p,j)\mapsto(\pi(p),f(p)j)\) in the horizontal trivialization. Its rank there is at most \(\dim X+\dim J\), since \(f(p)\in H\subseteq J\). This bound holds on a nonempty analytic open set, hence also at a general point. The generic rank is \(\dim Q=\dim X+\dim K\) by dominance in characteristic zero. Hence \(\dim K\leqslant\dim J\), proving \eqref{eq:gal}.
\end{proof}

\begin{example}[The exponential connection]\label{ex:connection}
For the exponential connection of \secref{3.2} we take \(W=L_1\). Then \(V=P\), \(X=Y\) and \(f(x,u)=ue^{-x}\). Varying \(u\) with \(x\) fixed gives \(H=\Gm\). Indeed, \(\Omega(u\partial_u)=1\), so the bound in \eqref{eq:rank} is sharp,
\[
                     \dim H=1=2-1=\dim V-\dim W.
\]
Since \(L_1\) is Zariski dense in \(P\), we also have \(\Gal(\nabla)=\Gm\), in agreement with \eqref{eq:gal}.
\end{example}

\subsection{The Ax--Schanuel theorem of BCFN}\label{part:4.2}
We shall now deduce \cite[Theorem~3.6]{BCFN} from Theorem~\ref{thm:horizontal}. We need a condition ensuring that if \(H\) has smaller dimension than \(G\), so does its Zariski closure.

Let \(\mathfrak h\subseteq\Lie G\) be a Lie subalgebra and \(H\) the connected immersed analytic subgroup with Lie algebra \(\mathfrak h\). The \emph{algebraic envelope} of \(\mathfrak h\) is
\[
                         \Lie\big(\overline H^{\zar}\big).
\]
In other words, it is the smallest Lie subalgebra of the form \(\Lie K\), with \(K\) an algebraic subgroup of \(G\), that contains \(\mathfrak h\). Indeed, since \(H\) is connected,
\[
   \mathfrak h\subseteq\Lie K
       \quad\Longleftrightarrow\quad H\subseteq K
       \quad\Longleftrightarrow\quad \overline H^{\zar}\subseteq K.
\]

A complex algebraic group \(G\) is \emph{sparse} if the algebraic envelope of every proper Lie subalgebra of \(\Lie G\) is still proper \cite[Definition~3.4]{BCFN}. Equivalently, for every connected immersed analytic subgroup \(H\) of \(G\),
\[
             H\subsetneq G^\circ\quad\Longrightarrow\quad
             \overline H^{\zar}\subsetneq G^\circ.
\]
For connected \(G\) this simply says that every proper connected immersed analytic subgroup of \(G\) has proper Zariski closure in \(G\).

Suppose now that \(\Gal(\nabla)=G\). For an irreducible closed algebraic subvariety \(B\subseteq Y\), the connection \(\nabla_B\) is the pullback of \(\nabla\) to \(B^{\sm}\) as in \secref{4.1}. Following \cite[Definition~3.1]{BCFN}, we call \(B\) \emph{\(\nabla\)-special} if it is maximal among the irreducible closed algebraic subvarieties of \(Y\) for which
\[
                        \Gal(\nabla_B)\subsetneq G.
\]
This condition is independent of the choice of a conjugate.

\begin{theorem}[{\cite[Theorem~3.6]{BCFN}}]\label{thm:bcfn}
Let \(G\) be a sparse complex algebraic group and let \(\pi:P\to Y\) be an algebraic right principal \(G\)-bundle over a smooth irreducible complex algebraic variety. Let \(\nabla\) be a flat algebraic principal connection with \(\Gal(\nabla)=G\).

Let \(Z\) be a closed algebraic subvariety of \(P\), let \(L\) be a horizontal leaf of \(\nabla\), and let \(W\) be an irreducible analytic subvariety of an open subset of \(P^{\an}\), with \(W\subseteq Z\cap L\).

If
\[
\dim Z<\dim W+\dim G,
\]
then \(\pi(W)\) is contained in a proper \(\nabla\)-special subvariety of \(Y\).
\end{theorem}
\begin{proof}[Proof from Theorem~\ref{thm:horizontal}]
We set
\[
V=\overline W^{\zar}\subseteq Z,
\qquad
X=\overline{\pi(W)}^{\zar}.
\]
By Theorem~\ref{thm:horizontal}, there is a connected immersed analytic subgroup \(H\) of \(G\) such that
\[
\dim H\leqslant\dim V-\dim W
\leqslant\dim Z-\dim W<\dim G.
\]
Thus \(H\subsetneq G^\circ\). Sparsity gives \(\overline H^{\zar}\subsetneq G^\circ\), so \(\dim\overline H^{\zar}<\dim G\).
By \eqref{eq:gal},
\[
\dim\Gal(\nabla_X)
=\dim\overline H^{\zar}<\dim G.
\]
Since \(\Gal(\nabla)=G\), we have \(X\ne Y\).

We choose an irreducible closed algebraic subvariety \(B\) of maximal dimension among those containing \(X\) and satisfying
\[
\Gal(\nabla_B)\subsetneq G.
\]
Such a choice is possible since \(X\) itself satisfies this condition. Then \(B\) is \(\nabla\)-special and
\[
\pi(W)\subseteq X\subseteq B\subsetneq Y.\qedhere
\]
\end{proof}

For the local interpretation of the theorem, which will be important in Section~\ref{part:5.3} and Appendix~\ref{sec:app}, see \cite[Remark~3.7]{BCFN}. Recall that two analytic sets through a point \(w\) define the same \emph{germ} at \(w\) if they agree on some neighbourhood of \(w\). Throughout this paper we consider reduced germs.

At a smooth point \(w\) of \(W\), the germ of \(W\) lies in the local leaf through \(w\) by the argument in \secref{4.1}. We choose an irreducible component of the local intersection containing this germ. Its dimension is at least \(\dim W\), and the conclusion extends to \(W\) by the identity principle.

\section{Schanuel's conjecture for power series}\label{sec:5}
At the beginning of Section~\ref{sec:4} we found the algebraic locus of the exponential graph directly. For several formal series we seek a lower bound on the dimension of their joint locus with their exponentials.

Let \(x_1,\ldots,x_n\in t\C[[t]]\) be linearly independent over \(\Q\), with \(n\geqslant1\). We set \(u_i=\exp(x_i)\), where the exponential is defined by substitution in its formal power series. Schanuel's power-series conjecture, proved by Ax \cite[pp.~252--253]{Ax71}, asserts that
\[
  \trdeg_{\C(t)}\C(t)(x_1,\ldots,x_n,u_1,\ldots,u_n)\geqslant n.
  \tag{SP}\label{eq:sp}
\]
We denote by \(\C(x,u)\) the field generated over \(\C\) by the \(2n\) series. It suffices to show \(\trdeg_\C\C(x,u)\geqslant n+1\), since
\[
 \trdeg_{\C(t)}\C(t)(x,u)
   =\trdeg_\C\C(t,x,u)-1
   \geqslant\trdeg_\C\C(x,u)-1.
\]

We shall prove the following more general result of Ax \cite[Corollary~1]{Ax71}.

\begin{theorem}[Ax]\label{thm:series}
Let \(x_1,\ldots,x_n\in(t_1,\ldots,t_m)\C[[t_1,\ldots,t_m]]\) be linearly independent over \(\Q\). Let \(u_i=\exp(x_i)\) and \(K=\operatorname{Frac}\C[[t_1,\ldots,t_m]]\). We set
\[
  r=\rk_K\left(\frac{\partial x_i}{\partial t_j}\right)_{i,j}.
\]
Then
\begin{equation}\label{eq:series}
 \trdeg_\C\C(x,u)\geqslant n+r.
\end{equation}
\end{theorem}
For \(m=1\) the rank is one since at least one series is nonconstant and the characteristic is zero. This proves \eqref{eq:sp} once we have \eqref{eq:series}.

We shall give two proofs of Theorem~\ref{thm:series}. Both proofs use the same algebraic variety
\[
           P=\Ga^n\times\Gm^n.
\]
We use capital letters \((X,U)\) for the coordinates on \(P\), reserving lower-case letters \((x,u)\) for the formal power series appearing in Theorem~\ref{thm:series}.

Both proofs also use the same horizontal leaf
\[
 L=\{(X,U)\in P^{\an}: U_i=e^{X_i}\text{ for }i=1,\ldots,n\}.
\]
The difference between the two proofs lies in the choice of the projection. In the first proof we use the projection onto \(\Ga^n\) and apply Theorem~\ref{thm:horizontal}. In the second proof we use the projection onto \(\Gm^n\) and apply the Ax--Schanuel theorem of BCFN (Theorem~\ref{thm:bcfn}).

\begin{center}
\renewcommand{\arraystretch}{1.27}
\begin{tabular*}{.96\linewidth}{@{\extracolsep{\fill}}lcc@{}}
\hline
 & \textbf{First proof} & \textbf{Second proof}\\
\hline
Total space & \(\Ga^n\times\Gm^n\) & \(\Ga^n\times\Gm^n\)\\
Base & \(\Ga^n\) & \(\Gm^n\)\\
Structure group & \(\Gm^n\) & \(\Ga^n\)\\[3pt]
Connection forms & \(\dfrac{\dd U_i}{U_i}-\dd X_i\) & \(\dd X_i-\dfrac{\dd U_i}{U_i}\)\\[5pt]
Horizontal leaf & \(L\) & \(L\)\\
Ax--Schanuel theorem & Theorem~\ref{thm:horizontal} & Theorem~\ref{thm:bcfn} (BCFN)\\
\hline
\end{tabular*}
\end{center}

\subsection{Preliminaries for the two proofs}\label{part:5.1}
On the bundle \(\pi_X:P\to\Ga^n\) we consider the \(n\)-fold product of the exponential connection of \secref{3.1}. Its horizontal lifts
\[
          \partial_{X_i}+U_i\partial_{U_i},\qquad i=1,\ldots,n,
\]
commute, so the connection is flat by Section~\ref{sec:1}. Its connection form has components
\[
              \Omega_i=\frac{\dd U_i}{U_i}-\dd X_i.
\]
The leaf through the identity \(p=(0,1)\) of \(P\) is precisely \(L\).

For \(t=(t_1,\ldots,t_m)\), the formal parametrization \(\gamma:t\mapsto(x(t),u(t))\) satisfies the equations \(U_i=e^{X_i}\) of \(L\). Its Jacobian has rank \(r\), since \(\partial u_i/\partial t_j=u_i\,\partial x_i/\partial t_j\) for all \(i,j\). Let \(V\) be its algebraic locus in \(P\). The substitution of \((x,u)\) in \(\C[X,U_1^{\pm1},\ldots,U_n^{\pm1}]\) has prime kernel, and its image has fraction field \(\C(x,u)\). Thus
\[
                         \dim V=\trdeg_\C\C(x,u).
\]

\begin{example}\label{ex:parabola}
Here \(n=2\), \(m=1\), and we take \(x_1=t\) and \(x_2=t^2\). Pulling back the product connection along the parabola \(t\mapsto(t,t^2)\), we recover two of the horizontal equations from the \hyperref[leaf-table]{table in \S\ref*{part:3.1}},
\[
          \frac{\dd U_1}{U_1}=\dd t,\qquad
          \frac{\dd U_2}{U_2}=2t\,\dd t.
\]
Although \(t\) and \(t^2\) are algebraically dependent, they are linearly independent over \(\Q\). Since \(r=1\), Theorem~\ref{thm:series} gives
\[
           \trdeg_\C\C(t,e^t,e^{t^2})\geqslant 3.
\]
Thus \(e^t\) and \(e^{t^2}\) are algebraically independent over \(\C(t)\). Geometrically, this means that the Zariski closure of the analytic curve
\[
            t\longmapsto(t,t^2,e^t,e^{t^2})
\]
is precisely the hypersurface \(X_2=X_1^2\) in \(P\).
\end{example}

Although the exponential series converges everywhere, the formal power series \(x_1,\ldots,x_n\) in Theorem~\ref{thm:series} need not converge at all. Consequently, \(\gamma\) need not define a holomorphic map. To apply either theorem of Section~\ref{sec:4}, we shall construct an irreducible analytic subvariety \(W\) of an open subset of \(P^{\an}\) such that
\[
            W\subseteq L,\qquad \overline W^{\zar}=V,\qquad
            \dim W\geqslant r.
\]

Following \cite[Remark~3.7 and Corollary~3.8]{BCFN}, we pass from a formal parametrization to an analytic germ. Recall that an analytic germ is \emph{irreducible} if it is not the union of two proper analytic subgerms. Since \(L\) is a graph, it suffices to do this in the \(X\)-coordinates. We write \(\C\{X\}\) for the ring of power series converging near the origin. As each \(x_i\) has zero constant term, formal substitution gives a homomorphism
\[
       \C\{X\}\longrightarrow\C[[t_1,\ldots,t_m]],\qquad
                 h\longmapsto h(x(t)).
\]
Its kernel is prime. By the analytic Nullstellensatz, it is the vanishing ideal of an irreducible analytic germ \((S,0)\).

We choose a sufficiently small irreducible representative \(S\) of \((S,0)\) and set
\[
                         W=\{(X,e^X):X\in S\}.
\]
Then \(W\) is irreducible, is analytic in an open subset of \(P^{\an}\) and lies in \(L\). For any \(F\in\C[X,U_1^{\pm1},\ldots,U_n^{\pm1}]\), the function \(F(X,e^X)\) is holomorphic near \(0\). By the identity principle and the definition of \(S\),
\[
 F|_W=0\quad\Longleftrightarrow\quad
 F(X,e^X)|_S=0\quad\Longleftrightarrow\quad
 F(x(t),u(t))=0.
\]
The algebraic locus of \(W\), that is, its Zariski closure, is therefore \(V\).

It remains to check that \(s:=\dim S=\dim W\) is at least \(r\). For one parameter, \(r=1\) and \(S\) cannot be a point, since some \(x_i\) is nonzero. In general, if \(s<n\), the analytic Jacobian criterion gives defining equations \(F_1,\ldots,F_k\) for \((S,0)\) whose Jacobian \(J_F\) has an \((n-s)\)-minor that does not vanish identically on \(S\). This minor stays nonzero after substitution of \(x(t)\), by the definition of the kernel. Differentiating the identities \(F_i(x(t))=0\) gives
\[
 J_F(x(t))\left(\frac{\partial x_i}{\partial t_j}\right)_{i,j}=0,
 \qquad r\leqslant n-\rk_K J_F(x(t))\leqslant s .
\]
For \(s=n\) the inequality is automatic.

We shall also use the fact that no nontrivial monomial in the \(U_i\) is constant on \(V\). Indeed, if \(U^b=\prod_i U_i^{b_i}\) is constant on \(V\) for \(b\in\Z^n\), its value is \(1\) at \(p\). Substituting our series gives
\[
 \exp\big(\textstyle\sum_i b_i x_i\big)=\textstyle\prod_i u_i^{b_i}=1 .
\]
Taking formal logarithms gives \(\sum_i b_i x_i=0\). By the assumed linear independence over \(\Q\), this implies \(b=0\).

Both proofs will use the following consequence of \cite[Proposition~2]{Ax71}, which also plays a crucial role in Ax's original proof \cite[pp.~258--259]{Ax71}. See also \cite[Claim~5 in the proof of Proposition~3.1]{Pil}. We give a geometric version of Ax's residue argument.

\begin{lemma}\label{lem:residues}
Let \(Z\) be an irreducible complex algebraic variety, \(h\in\C(Z)\) and \(g_i\in\C(Z)^\times\). Suppose
\[
   \dd h=\sum_{i=1}^n a_i\,\frac{\dd g_i}{g_i}
   \quad\text{in }\Omega^1_{\C(Z)/\C},\qquad 0\ne a\in\C^n .
\]
Then \(\prod_i g_i^{b_i}\in\C^\times\) for some \(0\ne b\in\Z^n\).
\end{lemma}
\begin{proof}
We work on a normal projective model of \(\C(Z)\), obtained, for instance, by normalizing the projective closure of an affine open subset of \(Z\). For each prime divisor \(D\) we choose a small analytic disk transverse to \(D\) at a general smooth point. In a local parameter \(z\) on the disk we have \(g_i=z^{m_i}v_i\), where \(v_i\) is a holomorphic unit and \(m_i=\operatorname{ord}_D(g_i)\). Then
\[
  \frac{\dd g_i}{g_i}=m_i\,\frac{\dd z}{z}+\frac{\dd v_i}{v_i}.
\]
Since the derivative of a Laurent series has zero residue, comparing residues gives
\[
             \sum_i a_i\operatorname{ord}_D(g_i)=0\qquad\text{for every }D .
\]
This homogeneous system has integer entries and only finitely many nonzero rows. A nonzero complex solution implies a nonzero rational solution by row reduction. Clearing denominators gives a nonzero solution \(b\in\Z^n\). The product \(g^b\) has no poles along any divisor, hence is regular by normality and constant by projectivity.
\end{proof}

The two proofs differ in the geometric origin of the differential relation to which we apply Lemma~\ref{lem:residues}.

\subsection{First proof of Ax's theorem using \texorpdfstring{the torus \(\Gm^n\)}{the n-dimensional torus}}\label{part:5.2}
We use the projection \(\pi_X\) of \secref{5.1}. Our aim is to show that the subgroup \(H\) in Theorem~\ref{thm:horizontal} has dimension \(n\).

\begin{proof}[First proof of Theorem~\ref{thm:series}]
We apply Theorem~\ref{thm:horizontal} to \(W\) from \secref{5.1}. Since \(W\subseteq L\), the horizontal section through a general point of \(W\) is \(X\mapsto(X,e^X)\). Its group coordinate \(f\) satisfies
\[
           f(X,U)=(U_i e^{-X_i})_{i=1}^n,\qquad
           \frac{\dd f_i}{f_i}=\Omega_i .
\]
If \(\dim H<n\), there exists a nonzero complex linear functional \(a\) on \(\C^n\) vanishing on \(\Lie H\). Locally \(f|_V\) takes values in \(H\), so its logarithmic differential takes values in \(\Lie H\) by Lemma~\ref{lem:tangency}(1). Thus on a nonempty analytic open piece of the smooth locus of \(V\), and hence as rational forms on \(V\),
\[
  0=\sum_i a_i\Omega_i,\qquad
  \dd\left(\sum_i a_iX_i\right)=\sum_i a_i\,\frac{\dd U_i}{U_i}.
\]
Lemma~\ref{lem:residues} with \(Z=V\) would make \(U^b\) constant for some \(b\ne 0\), contrary to the observation in \secref{5.1}. Consequently
\[
          n=\dim H\leqslant\dim V-\dim W\leqslant\dim V-r.
\]
This proves \eqref{eq:series}, hence \eqref{eq:sp}.
\end{proof}

\begin{remark}\label{rem:independence}
To deduce the inequality for power series we use only two conclusions of Theorem~\ref{thm:horizontal}, namely the local containment of \(f(V)\) in an analytic subgroup \(H\) and the inequality
\[
                        \dim H\leqslant\dim V-\dim W.
\]
The subgroup assertion is essential to this argument. Indeed, a rank defect of \(\Omega|_{TV}\) alone would only give a linear dependence of the forms \(\Omega_i\) over \(\C(V)\), whereas Lemma~\ref{lem:residues} requires constant coefficients. In Ax's original proof, the passage from functional to constant coefficients is achieved by means of \cite[Proposition~1]{Ax71}.

By Corollary~\ref{cor:exp-ax}, in the exponential case both conclusions also follow from Ax's analytic intersection theorem \cite[Theorem~1]{Ax72}. Thus the above proof can be carried out independently of the result announced in Theorem~\ref{thm:horizontal}.
\end{remark}
\subsection{Second proof of Ax's theorem using \texorpdfstring{the vector group \(\Ga^n\)}{the n-dimensional vector group}}\label{part:5.3}
We now apply \cite[Theorem~3.6]{BCFN} independently of its deduction in \secref{4.2}. The additive connection used below already occurs in \cite[\S8, proof of Theorem~8.1]{BCFN}. Compare also the first case in the proof of their Theorem~8.2, where they invoke \cite[Proposition~2]{Ax71}. Here we apply the residue argument on the Zariski closure \(Q\) of a horizontal leaf.

We keep the same \(V\), \(W\) and \(L\). To apply Theorem~\ref{thm:bcfn} we need a sparse structure group.

The structure group \(\Gm^n\) of the projection \(\pi_X\) fails to be sparse for \(n\geqslant2\). To see this, we choose \(\Q\)-linearly independent complex numbers \(\lambda_1,\ldots,\lambda_n\). The line \(\C\lambda\) is a proper Lie subalgebra of \(\Lie(\Gm^n)\), but the analytic subgroup
\[
 s\longmapsto (e^{\lambda_1s},\ldots,e^{\lambda_ns})
\]
is Zariski dense. Indeed, distinct Laurent monomials restrict to exponentials with distinct exponents \(\sum_i b_i\lambda_i\). A relation among \(k\) such exponentials and its first \(k-1\) derivatives at zero give a Vandermonde system, so every coefficient is zero.

By contrast, every complex linear subspace of \(\Lie(\Ga^n)\) is itself an algebraic vector subgroup under the usual identification with \(\C^n\). Hence \(\Ga^n\) is sparse. The two Lie algebras are isomorphic. For \(n\geqslant2\), however, their collections of algebraic Lie subalgebras differ.
For \(n=1\) both groups are sparse. How can we use the vector group for every \(n\) while keeping the same horizontal leaves?

It suffices to interchange the projections. On \(P=\Ga^n\times\Gm^n\) we take the projection \(\pi_U\) onto \(U\), with the new right action \((X,U)\cdot c=(X+c,U)\), \(c\in\Ga^n\). For this action we use the forms
\[
 \widetilde\Omega_i=\dd X_i-\frac{\dd U_i}{U_i}=-\Omega_i.
\]
The sign gives \(\widetilde\Omega(c,0)=c\), and translations of \(X\) preserve these forms. By \secref{2.3} they define a principal connection \(\widetilde\nabla\). The horizontal lift of a base tangent vector \(b\) is \(((b_i/U_i)_i,b)\).

Here the distinction made in Section~\ref{sec:1} matters. The vertical space depends on the projection, whereas the horizontal space depends on the connection. In the same tangent coordinates \((a,b)\) at \((X,U)\) the two projections give different vertical spaces,
\[
 \begin{aligned}
 \pi_X(X,U)=X &\qquad \ker\dd\pi_X=\{0\}\times\C^n,\\
 \pi_U(X,U)=U &\qquad \ker\dd\pi_U=\C^n\times\{0\}.
 \end{aligned}
\]
The horizontal distribution stays the same. In fact
\[
 \ker\widetilde\Omega=\ker\Omega
  =\{(a,b):b_i=U_i a_i\text{ for every }i\}.
\]
Thus the new connection is flat and has the same horizontal leaves.

Near the identity \(1\) of \(\Gm^n\), the horizontal section through \(p=(0,1)\) satisfies \(X_i=\log U_i\). No such section exists globally, since continuation around \(U_i=0\) adds \(2\pi\mathrm i\) to \(X_i\). The global leaf is still the exponential graph \(L\). On a logarithm chart the new group coordinate is the vector \((X_i-\log U_i)_i\), with differential \(\widetilde\Omega\).

For instance, when \(n=1\), the pieces of the global leaf over a small disk about \(1\) in \(\C^\times\) are given by \(X=\log U+2\pi\mathrm i k\), \(k\in\Z\), where \(\log 1=0\). The section through \((0,1)\) selects just the piece with \(k=0\). This gives the strict inclusion mentioned in \secref{3.2}.

It remains to compute the differential Galois group. For \(\widetilde\nabla\) the leaf \(L\) is a product of copies of the dense graph considered at the beginning of Section~\ref{sec:4}. It is dense in \(P\), since one can test an algebraic equation one pair of coordinates at a time, keeping the remaining pairs fixed. Thus every translation of \(X\) stabilizes its closure, giving
\[
 \Gal(\widetilde\nabla)=\Ga^n .
\]

\begin{proof}[Second proof of Theorem~\ref{thm:series}]
Suppose, towards a contradiction, that \(\dim V<n+r\). The irreducible analytic subvariety \(W\) constructed in \secref{5.1} lies in \(V\cap L\), has algebraic locus \(V\) and satisfies \(\dim W\geqslant r\). Thus
\[
 \dim V<n+r\leqslant\dim W+\dim\Ga^n .
\]
The base \(\Gm^n\) is smooth and irreducible. We have checked flatness, sparsity and fullness of the differential Galois group. Applying Theorem~\ref{thm:bcfn} with \(Z=V\) and \(\pi=\pi_U\) gives a proper \(\widetilde\nabla\)-special subvariety \(B\subsetneq\Gm^n\) containing \(\pi_U(W)\). The inverse image \(\pi_U^{-1}(B)\) is closed algebraic and contains \(W\). Hence it contains \(V\), so \(\pi_U(V)\subseteq B\).

We now use the specialness of \(B\) to obtain an integer relation. Let \(Q\) be the Zariski closure of a horizontal leaf of \(\widetilde\nabla_B\) over the smooth locus \(B^{\sm}\) of \(B\). By \cite[Lemmas~2.2--2.3]{BCFN}, \(Q\) is irreducible and is a principal bundle over \(B^{\sm}\) for its stabilizer \(J=\Gal(\widetilde\nabla_B)\). By specialness, \(J\) is a proper algebraic subgroup of \(\Ga^n\). By \cite[Proposition~2.9]{BCFN}, the form \(\widetilde\Omega|_{TQ}\) takes values in \(\Lie J\). Since \(\Lie J\) is a proper subspace of \(\C^n\), there exists a nonzero complex linear functional \(a\) on \(\C^n\) vanishing on \(\Lie J\). On \(Q\) we get
\[
 0=\sum_i a_i\widetilde\Omega_i,\qquad
 \dd\left(\sum_i a_iX_i\right)=\sum_i a_i\frac{\dd U_i}{U_i}.
\]
Lemma~\ref{lem:residues} gives \(U^b=c\) on \(Q\) for some \(0\ne b\in\Z^n\) and \(c\in\C^\times\).

This relation involves only the base coordinates \(U\). Since \(Q\) projects onto \(B^{\sm}\), it holds throughout \(B^{\sm}\), hence on its closure \(B\). Thus
\[
 \pi_U(V)\subseteq B\subseteq\{U:U^b=c\}.
\]
So \(U^b\) is constant on \(V\), contrary to the observation in \secref{5.1}. We conclude that
\[
 \trdeg_\C\C(x,u)=\dim V\geqslant n+r.
\]
This proves \eqref{eq:series} and hence \eqref{eq:sp}.
\end{proof}

In the first proof we applied Lemma~\ref{lem:residues} on \(V\), using a linear functional annihilating \(\Lie H\). In the second we applied it on \(Q\), using a linear functional annihilating \(\Lie J\). The resulting multiplicative relation descends to \(V\) because it involves only the coordinates on the base of the second projection.

There is another interesting consequence of interchanging the two projections. The second principal connection arises from a Gauss--Manin connection, and hence our second proof of Ax's theorem admits an interpretation in terms of periods. We explain this in Appendix~\ref{sec:gm}.

\appendix
\section{Ax's analytic intersection theorem}\label{sec:app}

We deduce Ax's analytic intersection theorem from \cite[Theorem~3.6]{BCFN}, using only trivial principal bundles with vector structure groups. We follow Ax's reduction to closed invariant differential forms \cite[pp.~1196--1197]{Ax72}. The theorem of BCFN takes the place of his argument with Lie derivatives. We rely on their original proof, so the argument is independent of Theorem~\ref{thm:horizontal}.

We use the term analytic subgroup for an immersed complex Lie subgroup, which need not be closed.

\begin{theorem}[{\cite[Theorem~1]{Ax72}}]\label{thm:ax}
Let \(J\) be a complex algebraic group and let \(A\) be a connected analytic subgroup of \(J^{\an}\). Let \(W\) be an irreducible analytic subvariety of an open subset of \(J^{\an}\) such that \(W\subseteq A\). Let \(V\) be the Zariski closure of \(W\) in \(J\).

Then there exists an analytic subgroup \(B\) of \(J^{\an}\) containing both \(A\) and \(V\) such that
\[
                  \dim B\leqslant\dim A+\dim V-\dim W.
\]
\end{theorem}

Ax used a corollary of his formal intersection theorem \cite[Theorem~1F]{Ax72} to give another proof of his theorem on algebraic independence of power series \cite[Theorem~2, pp.~1201--1202]{Ax72}. For the necessary irreducibility hypothesis in the formal setting, see \cite[\S6.1]{Green}.

Before proving Theorem~\ref{thm:ax}, we collect three lemmas. The first two concern analytic subgroups of complex Lie groups. The third is a consequence of the Ax--Schanuel theorem of BCFN and constitutes the main ingredient of our proof.

\begin{lemma}\label{lem:brackets}
Let \(M\) be a complex algebraic group and \(A\) a Zariski dense connected analytic subgroup of \(M^{\an}\). We write \(\mathfrak m=\Lie M\) and \(\mathfrak a=\Lie A\). Then
\[
                    [\mathfrak m,\mathfrak m]\subseteq\mathfrak a.
\]
\end{lemma}

\begin{proof}
We give a variant of the argument in \cite[Remarks~4--5, pp.~1196--1197]{Ax72}. The stabilizer of \(\mathfrak a\) under the adjoint action of \(M\) on \(\mathfrak m\) is algebraic. It contains \(A\), hence all of \(M\). Thus \(\mathfrak a\) is an ideal of \(\mathfrak m\), and the adjoint action induces an algebraic action of \(M\) on \(D=\mathfrak m/\mathfrak a\).

For \(\xi\in\mathfrak a\), the differential of this action sends the class of \(v\in\mathfrak m\) to the class of \([\xi,v]\), which is zero. Since \(A\) is connected, it acts trivially on \(D\). The kernel of the action of \(M\) on \(D\) is algebraic and contains \(A\), so it is all of \(M\). Differentiating, we obtain \([\xi,v]\in\mathfrak a\) for all \(\xi,v\in\mathfrak m\).
\end{proof}

\begin{unnumremark}
A stronger formal analogue of Lemma~\ref{lem:brackets} holds in arbitrary characteristic. Let \(M\) be a smooth algebraic group with Lie algebra \(\mathfrak m\) and let \(\mathcal A\leqslant\widehat M\) be a formal subgroup Zariski dense in \(M\). By \cite[Proposition~1.5]{K19}, there is an algebraic subgroup \(H\leqslant M\) such that \(\widehat{H^{\mathrm{der}}}\subseteq\mathcal A\subseteq\widehat H\), where \(H^{\mathrm{der}}\) is its derived group. By density \(H=M\), so
\[
  \widehat{M^{\mathrm{der}}}\subseteq\mathcal A,\qquad
  [\mathfrak m,\mathfrak m]\subseteq\Lie(M^{\mathrm{der}})\subseteq\Lie\mathcal A.
\]
The proof of Lemma~\ref{lem:brackets} does not carry over directly to positive characteristic, since an action with zero differential need not be trivial.
\end{unnumremark}

\begin{lemma}\label{lem:tangency}
Let \(C\) be a connected analytic subgroup of a complex Lie group \(J\), and let \(\theta_J\) be the left Maurer--Cartan form on \(J\).
\begin{enumerate}
\item If \(h:N\to J\) is a holomorphic map from a complex manifold whose image is contained in \(C\) as a set, then
\[
           (h^*\theta_J)_p(T_pN)\subseteq\Lie C
           \qquad(p\in N).
\]
\item Let \(V\) be an irreducible complex analytic subvariety of \(J\) with smooth locus \(Y\). If \(Y\cap C\ne\varnothing\) and
\[
           (\theta_J)_y(T_yY)\subseteq\Lie C
           \qquad(y\in Y),
\]
then \(V\subseteq C\).
\end{enumerate}
\end{lemma}

\begin{proof}
The left cosets of \(C\) form a foliation of \(J\). In a foliation chart the connected local pieces of the leaves, called plaques, are the fibres of a holomorphic submersion \(\rho\). At each point \(z\) of the chart we have
\[
           \ker(\dd\rho)_z=\dd(L_z)_e\Lie C
                         =(\theta_J)_z^{-1}(\Lie C).
\]

For (1), we choose a chart about \(h(p)\). In the intrinsic topology of \(C\) the inverse image of the chart has at most countably many connected components, since \(C\) is second countable and locally connected. The map \(\rho\) is constant on each of them. Thus \(\rho\circ h\) has countable image on a small connected neighbourhood of \(p\). This image is a point, since otherwise some real coordinate would range over a nondegenerate interval. The formula for \(\ker\dd\rho\) proves (1).

For (2), the same formula shows that \(\rho\) is locally constant on \(Y\) in each chart. Since \(Y\) is connected by irreducibility, it lies in a single leaf. This leaf is \(C\), as \(Y\) meets \(C\).

We must still consider \(x\in V\setminus Y\), since \(C\) need not be closed. Since the branches are locally finite and \(Y\) is dense in \(V\), we may choose an irreducible analytic branch of \(V\) at \(x\) meeting \(Y\) in a chart about \(x\). On a nonempty open piece of this branch in \(Y\) the map \(\rho\) is constant. By the identity principle it is constant on the branch. Hence \(x\) lies on a plaque meeting \(Y\subseteq C\), so \(x\in C\).
\end{proof}

\begin{lemma}\label{lem:span-rank}
Let \(Y\) be a smooth irreducible complex algebraic variety, \(D\) a finite-dimensional complex vector space and \(\eta\) a closed algebraic \(D\)-valued one-form on \(Y\). We set
\begin{equation}\label{eq:span}
  E=\operatorname{span}_{\C}\{\eta_y(v):y\in Y,\ v\in T_yY\}\subseteq D.
\end{equation}
Suppose that \(W\) is a connected complex submanifold of an open subset of \(Y^{\an}\), Zariski dense in \(Y\), and that \(\eta|_{TW}=0\). Then
\begin{equation}\label{eq:cost}
    \dim E=\rk_{\C(Y)}\eta\leqslant\dim Y-\dim W.
\end{equation}
\end{lemma}

In \eqref{eq:span} we take the span over \emph{all} points of \(Y\). The equality in \eqref{eq:cost} says that at a general point \(y\) the single subspace \(\eta_y(T_yY)\) already equals \(E\).

\begin{proof}
The conclusion is immediate if \(E=0\). Otherwise, we view \(E\) as a vector group. Since \(\eta\) takes values in \(E\), the product formula in \secref{2.3} gives a principal connection on
\[
  \pi\colon Y\times E\longrightarrow Y,\qquad
  \Omega=\dd z-\eta,
\]
where \(z\) is the vector coordinate and we suppress the two pullbacks. The connection is algebraic and flat, since \(\dd\eta=0\) and \(E\) is commutative. Its structure group is sparse by \secref{5.3}.

\smallskip
\noindent\textit{Step 1. The differential Galois group of the auxiliary connection.}
The zero section \(s(y)=(y,0)\) satisfies \(s^*\Omega=-\eta\). As \(\eta|_{TW}=0\) and \(W\) is connected, \(s(W)\) lies in a single horizontal leaf \(L\). Let \(Q\) be the Zariski closure of the entire leaf \(L\) in \(Y\times E\), and let \(K\leqslant E\) be its stabilizer. Since \(W\) is Zariski dense in \(Y\), we have \(s(Y)\subseteq Q\).

By \cite[Lemmas~2.2--2.3 and Definition~2.4]{BCFN}, \(Q\) is a principal \(K\)-bundle over \(Y\) and \(K\) is the differential Galois group for this choice of leaf. The form \(\Omega\) on \(TQ\) takes values in \(\Lie K\) by \cite[Proposition~2.9]{BCFN}. Pulling back by \(s\) gives
\[
                -\eta_y(T_yY)\subseteq\Lie K\qquad (y\in Y).
\]
These subspaces span \(E\) by \eqref{eq:span}. Thus \(\Lie K=E\), whence \(K=E\) by connectedness of \(E\).

\smallskip
\noindent\textit{Step 2. Application of the Ax--Schanuel theorem of BCFN.}
Let \(r\) be the generic rank of \(\eta\). Since \(W\) is Zariski dense in \(Y\), we may choose \(w\in W\) at which \(\eta\) has rank \(r\). Near \(w\), let \(\Phi\) be an \(E\)-valued holomorphic primitive of \(\eta\), normalized by \(\Phi(w)=0\).

The local leaf through \((w,0)\) is the graph of \(\Phi\), since the equation of horizontality is \(\dd z=\eta\). Its intersection with the zero section is given by \(\Phi=0\). By the holomorphic constant rank theorem \cite[Theorem~1.10]{Ad}, this is a smooth irreducible germ \(T\) of dimension \(\dim Y-r\). Since \(T\) contains the germ of \(s(W)\) at \(s(w)\), its projection is Zariski dense in \(Y\) by connectedness of \(W\) and the identity principle.

Suppose that \(r<\dim E\). Then
\[
     \dim(Y\times\{0\})=\dim Y<\dim T+\dim E.
\]
By \cite[Theorem~3.6 and Remark~3.7]{BCFN}, applied to this whole local intersection, the projection of \(T\) is contained in a proper special subvariety of \(Y\), a contradiction. Thus \(r=\dim E\). Since \(\dim W\leqslant\dim T=\dim Y-r\), this proves \eqref{eq:cost}.
\end{proof}

\begin{proof}[Proof of Theorem~\ref{thm:ax}]
We set \(M=\overline A^{\zar}\). Then \(M\) is an algebraic subgroup of \(J\) containing \(V\). We write
\[
  \mathfrak m=\Lie M,\qquad \mathfrak a=\Lie A,\qquad
  D=\mathfrak m/\mathfrak a
\]
and let \(q\colon\mathfrak m\to D\) be the quotient map.

\smallskip
\noindent\textit{Step 1. A closed invariant differential form.}
Using the left Maurer--Cartan form of \secref{2.1}, we define the algebraic \(D\)-valued one-form
\[
                       \eta=q\circ\theta_M
\]
on \(M\). By the Maurer--Cartan equation of \secref{2.3} and Lemma~\ref{lem:brackets},
\[
          \dd\eta=q\,\dd\theta_M
             =-\tfrac12 q[\theta_M,\theta_M]=0.
\]
We have only taken a quotient of vector spaces, thus avoiding the difficulty that \(A\) need not be closed in \(M^{\an}\).

The irreducibility of \(W\) implies that of \(V\). We set \(Y=V^{\sm}\). By density we may choose a small connected open piece \(W_0\) of \(W^{\mathrm{reg}}\cap Y\). By irreducibility and the identity principle, \(W_0\) is still Zariski dense in \(V\). We apply Lemma~\ref{lem:tangency}(1) to the inclusion \(W_0\hookrightarrow M^{\an}\) with image in \(A\). Since \(q\) vanishes on \(\mathfrak a\), we have \(\eta|_{TW_0}=0\).

\smallskip
\noindent\textit{Step 2. The dimension estimate.}
Let \(E\subseteq D\) be the span of all values of \(\eta|_Y\), as in \eqref{eq:span}. Applying Lemma~\ref{lem:span-rank} to \(Y\), \(\eta|_Y\) and \(W_0\), we obtain
\[
     \dim E=\rk_{\C(V)}(\eta|_Y)\leqslant\dim V-\dim W.
\]
In particular, \(\eta_y(T_yY)=E\) at a general point \(y\in Y\).

\smallskip
\noindent\textit{Step 3. Construction of the analytic subgroup.}
We set \(\mathfrak b=q^{-1}(E)\). This is a Lie subalgebra, since \([\mathfrak m,\mathfrak m]\subseteq\mathfrak a\subseteq\mathfrak b\) by Lemma~\ref{lem:brackets}. Let \(B\) be the leaf through the identity of the left-invariant distribution given by \(\mathfrak b\). For \(b\in B\) the translate \(bB\) is the leaf through \(b\), so \(bB=B\). Thus \(B\) is a connected immersed analytic subgroup with Lie algebra \(\mathfrak b\). Since \(A\) is connected and \(\mathfrak a\subseteq\mathfrak b\), we have \(A\subseteq B\).

For every \(y\in Y\) we have \((\theta_M)_y(T_yY)\subseteq\mathfrak b\) by the definition of \(E\). Moreover \(W_0\subseteq Y\cap B\). Since \(V^{\an}\) is irreducible, Lemma~\ref{lem:tangency}(2) gives \(V\subseteq B\). Finally \(q|_{\mathfrak b}\) has image \(E\) and kernel \(\mathfrak a\). Hence by Step~2,
\[
 \dim B=\dim A+\dim E\leqslant\dim A+\dim V-\dim W.\qedhere
\]
\end{proof}

\begin{remark}\label{rem:minimality}
The subgroup \(B\) constructed above is the smallest connected immersed analytic subgroup of \(J^{\an}\) containing both \(A\) and \(V\). Indeed, by the definition of \(E\), we have
\[
 \mathfrak b=\mathfrak a+
 \operatorname{span}_{\C}\{(\theta_M)_y(v):y\in Y,\ v\in T_yY\}.
\]
Let \(C\) be any connected immersed analytic subgroup of \(J^{\an}\) containing both \(A\) and \(V\). By Lemma~\ref{lem:tangency}(1), applied to the maps from \(A\) and \(Y\) into \(J^{\an}\), we have
\[
 \mathfrak a\subseteq\Lie C,\qquad
 (\theta_J)_y(T_yY)\subseteq\Lie C
 \quad(y\in Y).
\]
Since the restriction of \(\theta_J\) to \(TM\) is \(\theta_M\) under the natural inclusion of Lie algebras, we obtain \(\mathfrak b\subseteq\Lie C\), and hence \(B\subseteq C\). Compare \cite[Corollary~1 to Theorem~1 and its proof, p.~1199]{Ax72}, after translating a point of \(W\) to the identity.

Moreover, by Step~2 of the proof of Theorem~\ref{thm:ax}, for a general point \(y\in Y\) we have
\[
                   \mathfrak b=\mathfrak a+(\theta_M)_y(T_yY).
\]
\end{remark}

\noindent The following corollary gives the two conclusions used in the first proof of Theorem~\ref{thm:series} in \secref{5.2}.

\begin{corollary}\label{cor:exp-ax}
In the notation of \secref{5.1}, let \(f\) be given by
\[
 f(X,U)=(U_i e^{-X_i})_{i=1}^n.
\]
There exists a connected analytic subgroup \(H\) of \((\Gm^n)^{\an}\) containing \(f(V)\) and satisfying
\[
                   \dim H\leqslant\dim V-\dim W.
\]
\end{corollary}

\begin{proof}
The total space of the product connection is itself an algebraic group
\[
                  J=\Ga^n\times\Gm^n,\qquad
            (X,U)(Y,T)=(X+Y,UT),
\]
where multiplication in the second coordinate is componentwise. The group coordinate \mbox{\(f:J^{\an}\to(\Gm^n)^{\an}\)} is a holomorphic homomorphism. The exponential graph \(A=\ker f\) is both the horizontal leaf \(L\) and a connected analytic subgroup of \(J^{\an}\).

Since \(W\subseteq A\) and \(V=\overline W^{\zar}\), we may take the connected subgroup \(B\) constructed in the proof of Theorem~\ref{thm:ax}. Then \(H=f(B)\) is a connected immersed analytic subgroup containing \(f(V)\). The kernel of \(f|_B\) is \(A\), so
\[
             \dim H=\dim B-\dim A\leqslant\dim V-\dim W.\qedhere
\]
\end{proof}

Even if \(H\) is not closed, Lemma~\ref{lem:tangency}(1) applied to the restriction of \(f\) to the smooth locus of \(V\) shows that its logarithmic differential takes values in \(\Lie H\). If \(\dim H<n\), a nonzero linear functional vanishing on \(\Lie H\) therefore gives exactly the relation used in \secref{5.2}. The rest of that proof applies without change. Thus Ax's analytic intersection theorem suffices for the first proof, independently of Theorem~\ref{thm:horizontal}.

\begin{example}\label{ex:ax-exp}
We take \(n=1\) and \(W=A=L_1\). Then \(\mathfrak a=\C(1,1)\) and \(M=V=J\) by the density argument at the beginning of Section~\ref{sec:4}. The map \(q(a,b)=b-a\) identifies \(D\) with \(\C\). With the notation of the proof of Theorem~\ref{thm:ax} we find
\[
 \theta_J=\left(\dd x,\frac{\dd u}{u}\right),\qquad
 \eta=\frac{\dd u}{u}-\dd x,\qquad E=\C .
\]
Thus \(\eta\) on \(J\) is precisely the connection form with which we started. The auxiliary connection on \(J\times\Ga\) has form \(\dd z-\eta\). Here \(\mathfrak b=\mathfrak m\), so \(B=J^{\an}\) and \(f(B)=\C^\times\). Both dimension bounds are attained,
\[
                 \dim B=2=1+2-1,\qquad \dim f(B)=1=2-1.
\]
\end{example}

\section{Algebraic displacement and two Ax--Schanuel theorems}\label{sec:disp}

In this appendix we announce the two main results of a forthcoming joint paper with Jakub Gogolok~\cite{Conn}. Both are Ax--Schanuel theorems in arbitrary characteristic. We first explain the main notion underlying both theorems in the context of complex algebraic geometry.

\subsection{Algebraic displacement}\label{part:B.1}

What do the horizontal coordinates in Theorem~\ref{thm:horizontal} have in common with holomorphic homomorphisms between complex algebraic groups?

For the exponential connection the group coordinate \(f(x,u)=ue^{-x}\) is transcendental, yet its logarithmic derivative is the algebraic one-form
\[
             f^*\theta_{\Gm}=\frac{\dd f}{f}
                  =\frac{\dd u}{u}-\dd x=\Omega.
\]

Let us compare the values of \(f\) at two nearby points. We have
\[
 \begin{aligned}
 f(x,u)^{-1}f(x+t,u+s)
    &=\left(1+\frac{s}{u}\right)e^{-t}\\
    &=1+\underbrace{\left(\frac{s}{u}-t\right)}_{\Omega_{(x,u)}(t,s)}
                 +\,\text{terms of degree at least two in \(t,s\)}.
 \end{aligned}
\]
Thus we recover the connection form from the linear term. Moreover, \emph{all} the coefficients of this Taylor expansion in \(t,s\) belong to \(\C[x,u,u^{-1}]\). They are regular on the whole of \(P\).

The quotient also has a geometric interpretation. Horizontal transport takes \((x,u)\) to \((x+t,ue^t)\). The element of \(\Gm\) which takes this last point to \((x+t,u+s)\) is precisely \((u+s)/(ue^t)\).

We give the definition in the setting of this paper. Let \(X\) be a smooth complex algebraic variety, \(o\in X\) and \(G\) a complex algebraic group. Let \(f\) be a holomorphic map from an analytic neighbourhood of \(o\) to \(G^{\an}\), with \(f(o)=e\). We choose local coordinates \(x=(x_1,\ldots,x_d)\) at \(o\) and \(z=(z_1,\ldots,z_m)\) at \(e\) given by regular algebraic functions, with \(z(e)=0\). We write \(x+t\) for the nearby point whose coordinates differ from those of \(x\) by \(t\).

\begin{definition}\label{def:displacement-analytic}
We say that \(f\) \emph{has algebraic displacement at \(o\)} if, writing
\[
 z_j\big(f(x)^{-1}f(x+t)\big)
       =\sum_{|\alpha|\geqslant 1}a_{j,\alpha}(x)t^\alpha
       \qquad(1\leqslant j\leqslant m),
\]
all the functions \(a_{j,\alpha}\) near \(o\) are restrictions of regular functions on a \emph{common} Zariski open neighbourhood of \(o\) in \(X\).
\end{definition}

In the exponential example we take \(z(g)=g-1\) on \(\Gm\). The following criterion shows that the definition is independent of the chosen coordinates.

\begin{proposition}\label{prop:criterion}
The map \(f\) has algebraic displacement at \(o\) if and only if the one-form \(f^*\theta_G\) near \(o\) is the restriction of a regular algebraic \(\Lie G\)-valued one-form on a Zariski open neighbourhood of \(o\).
\end{proposition}
\begin{proof}
For fixed \(x\) we set \(F_x(y)=f(x)^{-1}f(y)\). Since \(F_x(x)=e\), we have
\[
               (\dd F_x)_x=(f^*\theta_G)_x.
\]
Thus the linear terms in Definition~\ref{def:displacement-analytic} give the coefficients of \(f^*\theta_G\) in the basis of \(\Lie G\) determined by \(z\). This proves one implication.

For the converse, we first consider the case of one variable with \(G=\Gm\). Writing \(a=f'/f\) and \(b_n=f^{(n)}/f\), we obtain
\[
  \frac{f(x+t)}{f(x)}=\sum_{n\geqslant 0} b_n(x)\frac{t^n}{n!},
  \qquad b_0=1,\qquad b_{n+1}=b_n'+a b_n.
\]
Thus all the \(b_n\) are regular on any open set where \(a\) is regular and \(\dd x\) is nowhere zero.

In general, let \(\eta\) be the algebraic one-form extending \(f^*\theta_G\) on a Zariski neighbourhood \(B\) of \(o\). After shrinking \(B\), we may assume that \(\dd x_1,\ldots,\dd x_d\) form a basis everywhere on \(B\). We denote the dual vector fields by \(\partial_1,\ldots,\partial_d\). By left invariance of \(\theta_G\), we have \(F_x^*\theta_G=f^*\theta_G\). Hence
\[
  (\dd F_x)_y(\partial_i)=
             \dd(L_{F_x(y)})_e\big(\eta_y(\partial_i)\big).
\]
Thus \(y\mapsto(y,F_x(y))\) carries \(\partial_i\) to the restriction of the algebraic vector field
\[
        D_i(y,g)=\big(\partial_i|_y,\dd(L_g)_e(\eta_y(\partial_i))\big)
           \qquad\text{on }B\times G.
\]
In particular, for a regular function \(h\) near \((x,e)\) we have
\[
   \partial_i\big(h(y,F_x(y))\big)=(D_i h)(y,F_x(y)).
\]
We apply this identity repeatedly to \(h(y,g)=z_j(g)\) and then set \(y=x\). Since \(F_x(x)=e\), we obtain
\[
        a_{j,\alpha}(x)=\frac{1}{\alpha!}
          \big(D_1^{\alpha_1}\cdots D_d^{\alpha_d}z_j\big)(x,e).
\]
All these functions are regular on the same \(B\), since the \(z_j\) are regular on a fixed Zariski neighbourhood of \(e\).
\end{proof}

We can now answer the question at the beginning of \secref{B.1}. For the group coordinate \(f\) of a horizontal trivialization through \(o\), we proved in \secref{3.2} that
\[
                         f^*\theta_G=\Omega.
\]
For a holomorphic group homomorphism \(f:J^{\an}\to G^{\an}\) between complex algebraic groups, differentiating \(f\circ L_p=L_{f(p)}\circ f\) gives
\[
                    f^*\theta_G=(\dd f)_e\circ\theta_J .
\]
Both forms are algebraic. Thus both maps have algebraic displacement by Proposition~\ref{prop:criterion}.

For the exponential connection the two descriptions apply to the same map \(f(x,u)=ue^{-x}\). As in the proof of Corollary~\ref{cor:exp-ax}, this is a homomorphism on \(J^{\an}\) for \(J=\Ga\times\Gm\), with kernel \(L_1\). For \(p=(x,u)\) and \(q=(y,v)\),
\[
             f(p)^{-1}f(q)=f(p^{-1}q)=\frac vu e^{-(y-x)}.
\]

In \secref{B.2} we formulate this condition for formal maps in arbitrary characteristic. In characteristic \(p>0\) the linear term no longer determines the higher terms. For instance, for the additive group and \(f(x)=x^p\) we have \(\dd f=0\), whereas \(f(x+t)-f(x)=t^p\). This is one reason for considering the displacement to all orders.

\subsection{Two Ax--Schanuel theorems in arbitrary characteristic}\label{part:B.2}
We now state the two theorems announced at the beginning of this appendix, under some simplifying assumptions.

Let \(k\) be an algebraically closed field of arbitrary characteristic, let \(V\) be an algebraic variety over \(k\), smooth at \(o\in V(k)\), and let \(\mathcal G\) be a smooth formal group over \(k\). We consider a formal map
\[
                    f:\widehat V_o\longrightarrow\mathcal G.
\]
Here \(\widehat V_o\) denotes the formal completion of \(V\) at \(o\). In local algebraic coordinates \(x=(x_1,\ldots,x_d)\) centred at \(o\), its ring of functions is the completed local ring \(\widehat{\mathcal O}_{V,o}=k[[x_1,\ldots,x_d]]\). Choosing formal coordinates at the identity of \(\mathcal G\), we can thus write \(f\) as a tuple of formal power series in \(x\) with zero constant terms.

\begin{definition}\label{def:displacement-formal}
As in Definition~\ref{def:displacement-analytic}, we say that \(f\) \emph{has algebraic displacement} if, in these coordinates, all the coefficients of the power series
\[
                            f(x)^{-1}f(x+t)
\]
in \(t\) are regular functions of \(x\) on a \emph{common} Zariski open neighbourhood of \(o\) in \(V\).
\end{definition}

\begin{unnumremark}
Let \(\mathcal G=\widehat A\), where \(A\) is a smooth connected commutative algebraic group. In characteristic zero, algebraic displacement is equivalent to specialness in the sense of \cite[Definition~3.10]{K19}. In positive characteristic, \(f\) is special in the sense of \cite[Definition~5.15 and Remark~5.18(2)]{K19} if and only if, for each \(N\), the coefficients of total \(t\)-degree at most \(N\) in \(f(x)^{-1}f(x+t)\) are regular on a Zariski open neighbourhood \(U_N\) of \(o\). This neighbourhood may depend on \(N\). The requirement of a common neighbourhood in Definition~\ref{def:displacement-formal} is strictly stronger. See \cite{Conn} for the comparison and an example distinguishing the two conditions.
\end{unnumremark}

Suppose that \(f\) has algebraic displacement in the sense of Definition~\ref{def:displacement-formal} and that \(\mathcal W\) is an integral closed formal subscheme of \(\widehat V_o\), Zariski dense in \(V\). We understand images of formal maps to be closed formal images. Thus the ideal defining \(f(\widehat V_o)\) is the kernel of the homomorphism on rings of functions induced by \(f\). It consists of all formal equations satisfied by the coordinates~of~\(f\).

\begin{theorem}[Displacement Theorem]\label{thm:displacement}
Suppose that \(f\) vanishes on \(\mathcal W\). Then \(f(\widehat V_o)\) is a smooth formal subgroup of \(\mathcal G\) and
\[
           \dim f(\widehat V_o)\leqslant\dim V-\dim\mathcal W.
\]
\end{theorem}

To see the connection with Theorem~\ref{thm:horizontal}, we take the completion of \(V\) at a general point \(o\) of \(W\). The completion of \(W\) at \(o\) is Zariski dense in \(V\) by the identity principle and injectivity of the analytic local ring into its completion. The horizontal coordinate of \secref{3.2}, restricted to \(V\), has algebraic displacement by Proposition~\ref{prop:criterion} and is equal to \(e\) on \(W\) near \(o\). Thus Theorem~\ref{thm:displacement} applies to its formalization.

What happens if, instead of assuming that \(f\) vanishes on \(\mathcal W\), we assume that it maps \(\mathcal W\) into a prescribed formal subgroup?

For our second theorem, let \(G\) be a smooth algebraic group over \(k\) and let \(\mathcal G=\widehat G\) denote its formal completion at the identity.

\begin{definition}\label{def:formal-orbit}
We call the closed formal image of a formal subgroup
\[
            \mathcal H\leqslant\widehat G\times\widehat G
\]
under the map \((g,h)\mapsto gh^{-1}\) a \emph{formal left--right orbit}.
\end{definition}

\begin{theorem}[Formal Orbit Theorem]\label{thm:formal-orbit}
\postdisplaypenalty=10000
Suppose that
\[
                        f(\mathcal W)\subseteq\mathcal A
\]
for a formal subgroup \(\mathcal A\leqslant\widehat G\). Then there is a formal left--right orbit \(\mathcal S\subseteq\widehat G\) containing both \(\mathcal A\) and \(f(\widehat V_o)\) and satisfying
\[
         \dim\mathcal S-\dim\mathcal A\leqslant\dim V-\dim\mathcal W.
\]
\end{theorem}

If \(G\) is commutative, the map in Definition~\ref{def:formal-orbit} is a homomorphism, so every formal left--right orbit is a formal subgroup. In~\cite{Conn} we show that, in general, the passage from formal subgroups to formal left--right orbits is essential.

Theorem~\ref{thm:displacement} is the main ingredient in our proof of Theorem~\ref{thm:formal-orbit}. In~\cite{Conn} we deduce Theorem~\ref{thm:horizontal} from the full Formal Orbit Theorem and prove the formal intersection theorem announced in~\cite[Theorem~6.1]{Green}.

\section{The exponential connection and the Gauss--Manin connection}\label{sec:gm}

In \secref{5.3} we changed the projection of \(\mathbb A^1\times\Gm\) and obtained a second principal connection with the same horizontal leaves. Can either of these connections be obtained from a Gauss--Manin connection? To make this question precise, we first explain how a connection on a vector bundle gives rise to a principal connection.

\subsection{Linear connections and principal connections}\label{part:C.1}
Let \(E\) be an algebraic vector bundle of rank \(n\) on a smooth complex algebraic variety \(Y\). A \emph{linear connection} on \(E\) is a \(\C\)-linear map of sheaves
\[
  \nabla:E\longrightarrow E\otimes_{\mathcal O_Y}\Omega^1_Y,\qquad
  \nabla(hv)=v\otimes\dd h+h\nabla v,
\]
where \(v\) is a local section of \(E\) and \(h\) is a local regular function. In a local basis, we write sections as columns and put \(\nabla=\dd-A\), where \(A\) is a matrix of one-forms. A section \(v\) is horizontal if \(\dd v=Av\).

A \emph{frame} at \(y\) is an isomorphism \(p:\C^n\to E_y\). The frames form a right principal \(\mathrm{GL}_n\)-bundle
\[
             \pi:P=\operatorname{Frame}(E)\longrightarrow Y,
\]
with \(p\cdot g=p\circ g\). A \emph{local frame} is a section of \(P\) over an open set \(U\subseteq Y\). In our local basis it is given by a map \(B:U\to\mathrm{GL}_n\) whose columns represent the frame vectors. The frame is horizontal precisely when each column is horizontal, that is, when
\[
                 \dd B=AB.
\]
To express the columns of \(\dd B-AB\) in the frame itself, we multiply by \(B^{-1}\) on the left. On \(P|_U\simeq U\times\mathrm{GL}_n\) we now use \(B\) for the matrix coordinate on the second factor. The induced principal connection \(\nabla^P\) on \(P\) has connection form
\[
      \Omega
                     =B^{-1}\dd B-B^{-1}AB.
\]
We suppress the pullback of \(A\) by \(\pi\). The formula is independent of the local basis since it expresses the covariant derivatives of the frame vectors in the frame itself. We have \(\Omega(B\xi)=\xi\) on vertical vectors and \(R_g^*\Omega=g^{-1}\Omega g\), as in \secref{2.3}.

We call \(\nabla\) \emph{flat} if \(\nabla^P\) is flat in the sense of Section~\ref{sec:1}. This agrees with the usual definition. Indeed, by \eqref{eq:curvature}, flatness of \(\nabla^P\) means that the left-hand side of the following identity vanishes. A direct calculation gives
\[
  \dd\Omega+\tfrac12[\Omega,\Omega]=B^{-1}(-\dd A+A\wedge A)B,
\]
where \(-\dd A+A\wedge A\) is the curvature matrix of \(\nabla\).

Suppose that \(\nabla\) is flat. Locally in the analytic topology, let \(F\) be the horizontal frame with \(F(y_0)=I\). All horizontal frames are then of the form \(F(y)C\) for constant \(C\). In the notation of \secref{3.2}, the horizontal group coordinate is
\[
                       f(y,B)=F(y)^{-1}B.
\]

For a smooth proper algebraic family \(X_y\) over \(Y\), the de Rham cohomology groups \(H^i_{\mathrm{dR}}(X_y)\) form a vector bundle with a canonical flat algebraic connection, the \emph{Gauss--Manin connection}. A~cohomology class varying with \(y\) is horizontal precisely when its integrals over locally transported cycles are constant. These integrals are called its \emph{periods}.

Choose a local basis of cohomology and a locally transported basis of homology with complex coefficients. We write \(\nabla=\dd-A\) in this cohomology basis. In the \emph{period matrix} \(\Pi\) the rows correspond to cycles and the columns to the chosen cohomology classes. The periods of a column \(v\) are the entries of \(\Pi v\). Thus the period matrix of the frame \(B\) is \(\Pi B\).

For the horizontal frame \(F\) normalized at \(y_0\) we have
\[
       \Pi(y)F(y)=\Pi(y_0),\qquad F(y)=\Pi(y)^{-1}\Pi(y_0).
\]
Differentiating the first equality and using \(\dd F=AF\), we obtain \(\dd\Pi=-\Pi A\). Hence for any local frame \(B\),
\[
             \dd(\Pi B)=\Pi(\dd B-AB).
\]
Since \(\Pi\) is invertible, the frame is horizontal if and only if its period matrix is locally constant. In terms of these periods, the group coordinate of \secref{3.2} is
\[
             f(y,B)=F(y)^{-1}B=\Pi(y_0)^{-1}\Pi(y)B.
\]
The same description applies to the relative cohomology of the family of pairs in \secref{C.3}.

\subsection{The first projection and irregular singularities}\label{part:C.2}
For the projection onto the \(x\)-axis, our bundle \(\mathbb A^1\times\Gm\) is the frame bundle of the trivial line bundle on \(\mathbb A^1\). On this line bundle we take
\[
              \nabla=\dd-\dd x.
\]
Putting \(B=u\) in the formula of \secref{C.1} gives precisely \(\Omega=\dd u/u-\dd x\). The normalized horizontal frame is \(e^x\).

What happens at infinity? In the local coordinate \(t=1/x\) the connection becomes
\[
                        \nabla=\dd+\frac{\dd t}{t^2}.
\]
A meromorphic change of frame adds a logarithmic derivative \(\dd g/g\). Writing \(g=t^m h\) with \(h\) holomorphic and nonzero at zero, we get
\[
                 \frac{\dd g}{g}=m\frac{\dd t}{t}+\frac{\dd h}{h}.
\]
This form has at most a simple pole, so the double pole cannot be removed. In other words, the exponential connection has an \emph{irregular singularity} at infinity.

The Gauss--Manin connection of a smooth proper algebraic family over a curve has only regular singularities at the missing points of the curve, by the regularity theorem (see \cite[(14.1) and (14.3)]{Katz}). Regularity passes to subquotients \cite[II, Proposition~1.13(i)]{Del}. Consequently, even after restriction to a nonempty Zariski open subset of \(\mathbb A^1\), this line connection cannot be a subquotient of such a Gauss--Manin connection.

The frame \(e^x\) is single-valued on \(\C\), so the analytic monodromy is trivial. On the other hand, the Zariski density of its graph gives the full differential Galois group \(\Gm\), as in Section~\ref{sec:4}.

\subsection{The second projection and the logarithm as a period}\label{part:C.3}
For the projection onto the \(u\)-axis, the local horizontal section through \((0,1)\) satisfies
\[
                    \dd x=\frac{\dd u}{u},\qquad x(1)=0.
\]
Hence, on a simply connected neighbourhood of \(1\) in \(\C^\times\),
\[
                    x(u)=\log u=\int_1^u\frac{\dd t}{t}.
\]
To continue this section to an arbitrary \(u\in\C^\times\), we choose a path from \(1\) to \(u\). Two choices differ by a loop, and a positive turn around zero adds \(2\pi\mathrm i\) to the integral. We would like to keep track of the path and the loop even at \(u=1\). For the pair \((\Gm,\{1,u\})\) the two endpoints then coincide, and the rank of the first relative cohomology drops from two to one.

Let \(S=\Gm\) with coordinate \(u\) and \(X=\Gm\times\mathbb A^1\) with coordinates \((t,s)\). In the fibre of the constant family \(X\times S\to S\) over \(u\) we mark the points
\[
              P_0=(1,0),\qquad P_1(u)=(u,1).
\]
The projection \(X\to\Gm\) induces an isomorphism on absolute de Rham cohomology by homotopy invariance. The second coordinate keeps the marked points distinct even when \(u=1\).

We set \(D_u=\{P_0,P_1(u)\}\) and \(E_u=H^1_{\mathrm{dR}}(X,D_u)\). The exact sequence of the pair gives
\[
 0\longrightarrow\C^2/\C(1,1)\longrightarrow E_u
       \longrightarrow H^1_{\mathrm{dR}}(X)\longrightarrow0.
\]
The first term is the cokernel of the restriction of constant functions on \(X\) to \(D_u\). This is where we use the fact that the two points remain distinct at \(u=1\).

As \(X\) is affine, we can compute \(E_u\) using the complex of global forms on \(X\) that restrict to zero on \(D_u\). Thus in degree one we divide by differentials of functions vanishing at both marked points. The form \(\dd s\) is exact on \(X\), but no primitive \(s+c\) vanishes at both points. Hence \(e=[\dd s]\) generates the one-dimensional kernel of \(E_u\to H^1_{\mathrm{dR}}(X)\). The class \(b=[\dd t/t]\) lifts a basis of \(H^1_{\mathrm{dR}}(X)\). Together they give a global basis \((e,b)\) of the rank-two bundle \(E\) over \(S\).

For a fixed local branch of the logarithm, we consider the path and the loop
\[
 \gamma_u(v)=\big(\exp(v\log u),v\big),\qquad
 \lambda(v)=\big(e^{2\pi\mathrm i v},0\big),\qquad 0\leqslant v\leqslant1.
\]
For the branch with \(\log 1=0\), the path \(\gamma_1\) simply joins \((1,0)\) to \((1,1)\). The classes of these paths give a locally transported basis of relative homology. Indeed, \(\lambda\) generates the first homology of \(X\), while \(\gamma_u\) joins the two marked points. Integrating \(\dd s\) and \(\dd t/t\) gives
\[
 \Pi(u)=
 \begin{pmatrix}
  \int_{\gamma_u}\dd s & \int_{\gamma_u}\dd t/t\\[2pt]
  \int_\lambda\dd s & \int_\lambda\dd t/t
 \end{pmatrix}
 =
 \begin{pmatrix}1&\log u\\0&2\pi\mathrm i\end{pmatrix}.
\]
The first column records the fact that \(\dd s\) has integral \(1\) along \(\gamma_u\) and integral \(0\) around \(\lambda\).

Let us compute the Gauss--Manin connection in the basis \((e,b)\). Over \(S\) we use the kernel of restriction of forms on \(X\times S\) to the two sections. Restriction is surjective in each degree, since two forms \(\eta_0,\eta_1\) on \(S\) lift to \((1-s)\eta_0+s\eta_1\), where we suppress the pullbacks. Passing to forms relative to \(S\) gives the complex used above on each fibre.

Following the construction of Katz and Oda \cite[pp.~203--204]{KO}, we filter this kernel complex by the number of differentials from the base. To differentiate a relative class, we lift its representative to an absolute form in the kernel and apply \(\dd\). The part with one base differential, written with that differential first, gives the covariant derivative after taking the relative class of the remaining factor. Changing the lift by a base differential times a function vanishing on both sections changes this factor by a relative exact form.

In our case the required lifts are
\[
        \widetilde e=\dd s,\qquad
        \widetilde b=\frac{\dd t}{t}-s\,\frac{\dd u}{u}.
\]
Both pull back to zero on the two sections. In particular, on the moving section \(t=u,\ s=1\), the two terms in \(\widetilde b\) cancel. Since
\[
     \dd\widetilde e=0,\qquad
     \dd\widetilde b=-\dd s\wedge\frac{\dd u}{u}
                    =\frac{\dd u}{u}\wedge\dd s,
\]
we get the \emph{Kummer connection}
\[
      \nabla e=0,\qquad \nabla b=e\otimes\frac{\dd u}{u}.
\]
This connection appears in \cite[Definition~39]{BV}. For a related calculation of the Gauss--Manin connection, see \cite[Proposition~3.5]{DF}.

How does this rank-two connection give rise to the principal \(\Ga\)-connection of \secref{5.3}? The basis \((e,b)\) identifies the frame bundle with
\[
             P=\operatorname{Frame}(E)\simeq S\times\mathrm{GL}_2.
\]
We restrict to frames whose first vector is \(e\) and whose second vector has the same class as \(b\) modulo the line spanned by \(e\). They form the subbundle \(R\subseteq P\) given by
\[
 \begin{aligned}
 S\times\mathbb A^1&\xrightarrow{\sim} R,\\
 (u,x)&\longmapsto (e_u,b_u-xe_u),
 \end{aligned}
 \qquad
 B(x)=\begin{pmatrix}1&-x\\0&1\end{pmatrix}.
\]
Here \(B(x)\) is the matrix of the indicated frame in the basis \((e_u,b_u)\). Let \(N=E_{12}\) be the matrix with a single \(1\) in position \((1,2)\) and zeros elsewhere. For \(\iota(c)=I-cN\) we have \(B(x)\iota(c)=B(x+c)\). Thus \(R\) is a reduction of \(P\) to \(\Ga\). In the order of coordinates used in \secref{5.3}, the projection is \((x,u)\mapsto u\) and the right action is \((x,u)\cdot c=(x+c,u)\).

By \secref{C.1} the period matrix of this frame is
\[
 \Pi(u)B(x)=
 \begin{pmatrix}1&\log u\\0&2\pi\mathrm i\end{pmatrix}
 \begin{pmatrix}1&-x\\0&1\end{pmatrix}
 =
 \begin{pmatrix}1&\log u-x\\0&2\pi\mathrm i\end{pmatrix}.
\]
Thus a local section \(u\mapsto (e_u,b_u-x(u)e_u)\) is horizontal precisely when \(\log u-x(u)\) is locally constant. This gives the horizontal equation \(\dd x=\dd u/u\) of \secref{5.3} directly from the periods.

We can also see this algebraically. The first vector \(e\) and the class of \(b\) in the quotient are horizontal, so the connection preserves \(R\). In fact,
\[
             \nabla(b-xe)=e\otimes\left(\frac{\dd u}{u}-\dd x\right).
\]
To check the sign of the principal connection form, recall that we write \(\nabla=\dd-A\). Thus \(A=-N\,\dd u/u\). Since \(B(x)=I-xN\) and \(N^2=0\), the formula of \secref{C.1} gives
\[
 \left.\Omega\right|_R
   =B^{-1}\dd B-B^{-1}AB
   =-N\left(\dd x-\frac{\dd u}{u}\right).
\]
As \((\dd\iota)_0(c)=-cN\), the form in the additive coordinate is precisely
\[
               \widetilde\Omega=\dd x-\frac{\dd u}{u}.
\]

For the branch with \(\log 1=0\), the horizontal frame normalized at \(1\) is \(F(u)=\Pi(u)^{-1}\Pi(1)=I-(\log u)N\). By \secref{C.1} the group coordinate of \(B(x)\) is
\[
   f(u,B(x))=\Pi(1)^{-1}\Pi(u)B(x)
   =\begin{pmatrix}1&\log u-x\\0&1\end{pmatrix}
   =\iota(x-\log u).
\]
We recognize the local horizontal group coordinate \(x-\log u\). A positive turn around zero changes the horizontal section by the translation \(x\mapsto x+2\pi\mathrm i\). On frames this amounts to right multiplication by \(\iota(2\pi\mathrm i)=I-2\pi\mathrm i N\). The translations obtained in this way form the subgroup \(2\pi\mathrm i\Z\), whose Zariski closure is the whole additive group.

There is also a period interpretation of the \emph{whole} leaf through \((0,1)\). For fixed \(u\), the classes \(\Gamma\in H_1(X,D_u;\Z)\) with boundary \([P_1(u)]-[P_0]\) are exactly \([\gamma_u]+k[\lambda]\), \(k\in\Z\), by the homology sequence of the pair. Hence
\[
  \left\{\int_\Gamma\frac{\dd t}{t}:
    \partial\Gamma=[P_1(u)]-[P_0]\right\}
     =\log u+2\pi\mathrm i\Z
     =\{x\in\C:e^x=u\}.
\]
This explains in terms of paths the distinction made in \secref{3.2} and \secref{5.3} between a local horizontal section and the leaf containing it.

Taking the product of \(n\) copies of these reduced bundles gives exactly the principal \(\Ga^n\)-bundle with connection used in the second proof of Theorem~\ref{thm:series}. Its differential Galois group is \(\Ga^n\), as checked in \secref{5.3}. For \(n=1\) both structure groups are sparse. For \(n\geqslant2\) only the vector group is sparse. This is where the choice of projection matters for the application of Theorem~\ref{thm:bcfn}.

In the following table the singularities are those of the linear connections. For the Kummer connection, \(\dd u/u\) has simple poles at zero and infinity.
\begin{center}
\small
\setlength{\tabcolsep}{6pt}
\renewcommand{\arraystretch}{1.20}
\smallskip
\begin{tabular}{@{}lll@{}}
\hline
 & First projection & Second projection\\
\hline
Base & \(\mathbb A^1\) with coordinate \(x\) & \(\Gm\) with coordinate \(u\)\\
Structure group & \(\Gm\) & \(\Ga\)\\
Connection form & \(\dd u/u-\dd x\) & \(\dd x-\dd u/u\)\\
Local section through \((0,1)\) & \(u=e^x\) & \(x=\log u\)\\
Analytic monodromy & \(\{1\}\) & \(2\pi\mathrm i\Z\)\\
Differential Galois group & \(\Gm\) & \(\Ga\)\\
Singularities & Irregular at \(\infty\) & Regular at \(0,\infty\)\\
Linear connection & \(\dd-\dd x\) & Kummer connection on \(H^1_{\mathrm{dR}}(X,D_u)\)\\
Frames & \(u\in\Gm\) & \((e_u,b_u-xe_u)\)\\
\hline
\end{tabular}
\par\smallskip
\end{center}

\begin{samepage}
We may now return to the question raised in the first paragraph of the introduction. Why should we write down both equations
\[
           \frac{\dd u}{u}=\dd x
           \qquad\text{and}\qquad
           \dd x=\frac{\dd u}{u}\,?
\]
We have seen that interchanging the two projections changes the structure group, the monodromy and the geometric origin of the connection. For the first projection, the exponential connection has an irregular singularity at infinity. For the second projection, we obtain the connection induced by the Gauss--Manin connection on a reduction of the frame bundle of a family of relative de Rham cohomology groups.

It is perhaps remarkable that both connections have exactly the same horizontal leaves.

\end{samepage}

\medskip
\noindent\emph{Use of AI.} I used ChatGPT (GPT-6.3 Astra) extensively in developing and checking mathematical arguments and in drafting and revising this paper.

\end{document}